\documentclass[12pt,a4paper]{article}
\usepackage[margin=30mm,top=30mm,bottom=30mm,headheight=16pt]{geometry}
\usepackage[T1]{fontenc}
\usepackage{mathpazo,amsmath,amssymb,amsthm,mathtools,microtype}
\usepackage{fancyhdr,enumitem,needspace,booktabs}
\usepackage[hidelinks,unicode,pdfauthor={Daniel J. F. Fox, A. Navarro Garmendia and J. Navarro Garmendia},
  pdftitle={Third-order symmetric divergence-free two-tensors of pseudo-Riemannian metrics},
  pdfsubject={Natural divergence-free metric tensors and curvature Lagrangians},
  pdfkeywords={Lovelock theorem, differential invariants, curvature, Chern-Simons forms, natural tensors},pdfdisplaydoctitle=true,bookmarksnumbered=true,bookmarksdepth=3]{hyperref}
\setlist{nosep,topsep=5pt,leftmargin=1.65em}
\allowdisplaybreaks[1]

\newtheorem{thm}{Theorem}[section]
\newtheorem{prop}[thm]{Proposition}
\newtheorem{lem}[thm]{Lemma}
\newtheorem{cor}[thm]{Corollary}
\newtheorem{tha}{Theorem}

\newtheorem{thb}{Theorem}

\newtheorem{thc}{Theorem}

\theoremstyle{definition}

\newtheorem{exmp}[thm]{Example}
\newtheorem{rem}[thm]{Remark}
\newcommand{\R}{\mathbb R}
\newcommand{\C}{\mathbb C}
\newcommand{\Id}{\mathrm{Id}}

\newcommand{\soalg}{\mathrm{so}}
\newcommand{\Sch}{\mathbb S}
\newcommand{\OO}{\mathrm O}
\newcommand{\cD}{\mathcal D}
\newcommand{\cR}{\mathcal R}
\newcommand{\cC}{\mathcal C}

\newcommand{\cH}{\mathcal H}
\newcommand{\cN}{\mathcal N}
\newcommand{\sfB}{\mathsf B}
\newcommand{\dd}{\mathrm d}
\newcommand{\w}{\mathbin{\wedge}}

\newcommand{\inner}[2]{\langle #1,#2\rangle}

\newcommand{\arxiv}[1]{\href{https://arxiv.org/abs/#1}{\mbox{arXiv:#1}}}
\newcommand{\doi}[2]{\href{https://doi.org/#1}{#2}}
\newcommand{\lead}[1]{\par\Needspace{3\baselineskip}\smallskip\noindent\textit{#1.}\enspace}

\DeclareMathOperator{\tr}{tr}

\DeclareMathOperator{\Sym}{Sym}

\DeclareMathOperator{\GL}{GL}

\DeclareMathOperator{\SO}{SO}

\DeclareMathOperator{\Un}{U}

\DeclareMathOperator{\Scal}{Scal}

\DeclareMathOperator{\Top}{Top}
\DeclareMathOperator{\im}{im}

\DeclareMathOperator{\Ric}{Ric}
\let\starop\star
\renewcommand{\star}{\mathord{\starop}}
\numberwithin{equation}{section}

\newcommand{\qel}{\mathsf q}
\newcommand{\cel}{\mathsf c}
\newcommand{\Test}{\mathcal{P}}
\begin{document}
\thispagestyle{plain}
\begin{center}
{\fontsize{18}{22}\selectfont\scshape Third-order symmetric divergence-free\\[.2em] two-tensors of pseudo-Riemannian metrics\par}
\vspace{1.15em}
{\scshape Daniel J. F. Fox, A. Navarro Garmendia and J. Navarro Garmendia}
\end{center}
\vspace{.55em}
\begin{abstract}
We give a complete classification, in every dimension and signature,
of the natural symmetric divergence-free two-tensors that depend on a
pseudo-Riemannian metric and its derivatives up to order three.
Without a choice of orientation, every such tensor depends only on
the metric and its curvature. With an orientation, two further families occur.

In dimension \(4t\) we construct \(t\) independent Euler--Lagrange
tensors from curvature polynomials of degrees \(2t+1,\ldots,3t\).
For \(t\ge2\) these tensors are new. For \(t=1\) we recover the
variation of a cubic curvature invariant found by Lovelock.
All fourth derivatives cancel, yet the trace of every nonzero linear
combination still has degree two in the third derivatives. In dimension \(4s-1\) the
additional tensors are exactly the generalized Cotton tensors.
They are trace-free and linear in the third derivatives.

We classify all curvature Lagrangians with equations of order at
most three. On the full metric jet bundle, every natural finite-order
Lagrangian with such equations is variationally equivalent to one
on this list.
\end{abstract}

\smallskip
\noindent{\small\textit{2020 Mathematics Subject Classification.}
Primary 53A55, 53B30. Secondary 53C25, 58E30.}
\medskip
\pdfbookmark[1]{Contents}{contents}
\begingroup
\makeatletter
\renewcommand*\l@section{\vskip 2.6pt\@dottedtocline{1}{0pt}{1.6em}}
\makeatother
\linespread{.98}\small
\tableofcontents
\endgroup
\clearpage

\section{Introduction}\label{intro}
\subsection{Which tensors have identically zero divergence?}

The inverse metric \(g^{-1}\) and the Einstein tensor
\[
             \Ric^{\sharp\sharp}-\tfrac12\Scal\,g^{-1}
\]
are symmetric and have zero divergence for every pseudo-Riemannian
metric \(g\). This follows from metric compatibility for the first
tensor and from the contracted Bianchi identity for the second. Both are natural, in the sense that their
construction commutes with pullback by local diffeomorphisms.
How many other tensors have these properties?

The answer depends on how many derivatives of the metric one allows.
If at most two derivatives are allowed, the inverse metric alone
suffices in dimension two. In dimensions three and four the two
examples above form a basis. In each dimension \(n\ge5\) there is
one further basis element of each curvature degree \(j\) with
\(2\le j<n/2\). This is Lovelock's theorem \cite{Lov,Rev,N}.
We denote these basis elements by \(L_j\), indexed by curvature
degree, with \(L_0=g^{-1}\) and \(L_1\) the negative of the Einstein
tensor. We call them the \emph{Lovelock tensors}. Choosing an
orientation adds nothing at this order. Proposition~\ref{secondorder}
proves the classification in both settings.

What changes if we allow third derivatives of the metric?
Without an orientation the same list remains complete.
With an orientation the first new examples occur in dimensions
three and four.

In dimension three the Cotton--York tensor is trace-free and linear
in the covariant derivative of curvature. In dimension four Lovelock
\cite{Lov69} found a cubic curvature Lagrangian whose Euler--Lagrange
tensor is quadratic in that derivative. A curvature Lagrangian
generally gives fourth-order equations. In this example all fourth
derivatives cancel, while the third derivatives survive even in the
trace.

Theorem~\ref{thA} shows that these two examples account for the two
possible types of third-order dependence. The generalized Cotton
tensors exhaust the linear case in dimensions \(4s-1\). In dimensions
\(4t\) we construct a basis of \(t\) Euler--Lagrange tensors for the
part that changes sign under reversal of orientation. For \(t\ge2\)
this gives new third-order tensors, beginning with two in dimension
eight. In every other dimension the divergence identity and symmetry
force the third derivatives to disappear.

We also study the metrics on which these Euler--Lagrange tensors
vanish. For example, the four-dimensional tensor vanishes on a
product of two connected Riemannian surfaces exactly when at least
one factor has constant curvature (Example~\ref{surfaceexample}).
On a closed half-conformally flat Riemannian Einstein four-manifold of
nonnegative scalar curvature, its vanishing forces constant sectional
curvature on each component (Corollary~\ref{rigidfour}).

\Needspace{10\baselineskip}
\subsection{The classification}

Fix a dimension \(n\ge2\) and a signature of index \(\nu\).%
\footnote{In dimension one all metrics are locally flat. Only constant
multiples of the inverse metric occur.}
A natural tensor of order at most \(r\) assigns to each oriented metric
\((g,o)\) a tensor \(T(g,o)\) whose value at \(x\) depends smoothly on
\(j_x^r g\) and which satisfies
\[
       T(\phi^*g,\phi^*o)=\phi^*T(g,o)
\]
for every local diffeomorphism \(\phi\). Unless otherwise stated, we
work on the entire jet bundle of the given signature, including flat
jets. The effect of restricting the domain is described in
Section~\ref{domains}. Suppressing \(o\), put
\[
 \cD_3=\{T\text{ natural of order at most three}\mid T^{ab}=T^{ba},
                    \ \nabla_a T^{ab}=0\ \text{for every }g\}.
\]
The involution \(T(g,o)\mapsto T(g,-o)\) splits this space into even
and odd parts. The even part consists of the tensors natural under all
local diffeomorphisms without a choice of orientation.

Let \(\mu_g\) be the oriented volume form. We identify a top form
\(f\mu_g\) with the density \(f|\mu_g|\) using \(o\), so the coefficient
of a fixed top form changes sign when \(o\) is reversed. On a coordinate
ball \(D\) the Euler--Lagrange tensor of a density \(\lambda\) is defined by
\begin{equation}\label{EL}
 \left.\frac{\dd}{\dd s}\right|_{s=0}\int_D\lambda(g+sh)
       =-\int_D h_{ab}\,\mathcal E(\lambda)^{ab}\,|\mu_g|,
 \qquad h\in\Gamma_c(\Sym^2T^*D).
\end{equation}
We write \(\mathcal E(f)\) for \(\mathcal E(f|\mu_g|)\). We call
a natural metric density of order at most two a \emph{curvature
Lagrangian}, since in an adapted frame its scalar coefficient is a
function of \(R\) alone (Proposition~\ref{jetcorrespondence}).
\lead{The orientation-independent tensors}\phantomsection\label{evenformulas}
For each \(j\ge0\), antisymmetrizing the indices of \(j\) curvature
factors gives a scalar \(\mathcal L_j\) and a two-tensor \(L_j\).
Writing \(\delta^{i_1\ldots i_r}_{j_1\ldots j_r}=\det(\delta^{i_a}_{j_b})\)
and lowering one tensor index, we define
\[
 \begin{aligned}
 \mathcal L_j&=4^{-j}\delta^{c_1\cdots c_{2j}}_{d_1\cdots d_{2j}}
 R^{d_1d_2}{}_{c_1c_2}\cdots R^{d_{2j-1}d_{2j}}{}_{c_{2j-1}c_{2j}},\\
 (L_j)^a{}_b&=4^{-j}\delta^{a c_1\cdots c_{2j}}_{b d_1\cdots d_{2j}}
 R^{d_1d_2}{}_{c_1c_2}\cdots R^{d_{2j-1}d_{2j}}{}_{c_{2j-1}c_{2j}} .
 \end{aligned}
\]
In particular \(L_0=g^{-1}\) and \(L_1=\tfrac12\Scal\,g^{-1}-\Ric^{\sharp\sharp}\).
The scalar \(\mathcal L_j\) is called the \(j\)-th Lovelock scalar.
Its first variation gives \(L_j=-2\mathcal E(\mathcal L_j)\)
by Lemma~\ref{lem:lovvar}.

\lead{The odd part in dimension \(4t\)}
At a point put \(V=T_xM\). A double form belongs to
\(\Lambda^a V^*\otimes\Lambda^b V^*\). We take the exterior product
separately in each factor and regard \(g,R\) as double forms of degrees
\((1,1),(2,2)\). A double form of degree \((p,p)\) acts on \(p\)-forms
by \((\alpha\otimes\beta)(\eta)=\inner{\beta}{\eta}\alpha\).
On \(\Lambda^{2t}V^*\) let \(\star\) denote the Hodge operator and put
\[
 A=\frac{R^t}{t!},\qquad D_k=\frac{R^k g^{2t-2k}}{k!(2t-2k)!},
                  \qquad 0\le k\le t .
\]
Thus \(D_0=\Id\) and \(D_t=A\). Products inside the following trace are
compositions of operators. Set
\begin{equation}\label{starform}
 I_{t,k}=(-1)^\nu\tr\big((\star A)^2(\star D_k)\big),
 \qquad H_{t,k}=\mathcal E(I_{t,k}).
\end{equation}
The three Hodge operators give the change of sign under orientation
reversal. The factor \((-1)^\nu\) gives the exterior formula
\eqref{eulerpoly} in every signature. The initial coefficient is a
Pontryagin scalar, so \(H_{t,0}=0\). For \(t=k=1\) we recover, up to
normalization, the cubic of Lovelock \cite{Lov69}, who obtained the
third-order equation in the four-dimensional variational problem with
a second-order Lagrangian. For the index formula see
\cite[eqs.~(2.8)--(2.9)]{CNCL} and \cite[\S5]{FNN}.

\lead{The odd part in dimension \(4s-1\)}
For a skew endomorphism \(X\) put \(c_j(X)=[z^{2j}]\det(\Id+zX)\).
For a partition \(\alpha\vdash s\) let \(c_\alpha=\prod_i c_{\alpha_i}\),
and write \(p(s)\) for the number of partitions of \(s\).
Let \(P\) be an orthogonally invariant homogeneous polynomial of degree
\(2s\) on skew endomorphisms. Choose an oriented pseudo-orthonormal
frame on \(D\) varying smoothly with the metric and fixed off the
support of the variation. With \(\gamma\) its Levi-Civita connection
matrix, define the generalized Cotton tensor \(C_P\) by
\begin{equation}\label{cottondef}
  \left.\frac{\dd}{\dd r}\right|_{0}
      \int_D\operatorname{CS}_P(\gamma_{g+rh})
    =\tfrac12\int_D h_{ab}C_P^{ab}\,|\mu_g|.
\end{equation}
The first variation is independent of the frame, as proved in
\eqref{cottonvariation}. For \(s=1\) this gives the Cotton--York tensor
up to a constant factor.

\Needspace{17\baselineskip}
\pdfbookmark[3]{Theorem A. Classification}{mainA}
\begin{tha}[Classification]\label{thA}
In any signature the even part of \(\mathcal D_3\) has basis
\(L_j\), \(0\le 2j<n\). The odd part has the following basis.
\begingroup
\setlength{\abovedisplayshortskip}{8pt plus 2pt minus 2pt}
\setlength{\belowdisplayshortskip}{9pt plus 2pt minus 2pt}
\renewcommand{\arraystretch}{1.12}
\[
\begin{array}{l@{\qquad}l@{\qquad}c}
 \toprule
 \textnormal{Dimension} & \textnormal{Basis of the odd part} & \textnormal{Number}\\
 \midrule
 4s-1 & C_{c_\alpha},\quad \alpha\vdash s & p(s)\\
 4t & H_{t,k},\quad 1\le k\le t & t\\
 4t+1,\ 4t+2 & \textnormal{none} & 0\\
 \bottomrule
\end{array}
\]
\endgroup
Every element is polynomial in \(R,\nabla R\), of degree at most two
in \(\nabla R\). In dimension \(4s-1\) every nonzero odd tensor is linear
in \(\nabla R\) and has order three. In dimension \(4t\) every nonzero
linear combination of \(H_{t,1},\ldots,H_{t,t}\) has order three, and so does its
trace. Both have degree two in \(\nabla R\).
\end{tha}

\begin{cor}\label{traceaffine}
The kernel of \(T\mapsto\tr_g T\) on \(\cD_3\) consists of the generalized
Cotton tensors in dimension \(4s-1\) and is zero otherwise.
The tensors in \(\cD_3\) affine in the third derivatives are precisely
the sums of Lovelock and generalized Cotton tensors.
\end{cor}

Here the trace is required to vanish for all metrics. A particular
metric may have \(\tr_g H_{t,k}=0\) and \(H_{t,k}\ne0\)
(Example~\ref{cancel}). The polynomial and degree bounds are proved in
Propositions~\ref{topdegree} and~\ref{boundrank2}.

\subsection{The inverse problem}

For the curvature matrix \(\Omega\) put \(p_\alpha=c_\alpha(\Omega)\), omitting
the usual powers of \(2\pi\). When \(n=4t\) and \(\alpha\vdash t\), define
\(J_\alpha\mu_g=p_\alpha\). A density is \emph{null} if its Euler--Lagrange tensor
vanishes identically. Two densities are variationally equivalent if their
difference is null.

\Needspace{12\baselineskip}
\pdfbookmark[3]{Theorem B. Curvature Lagrangians}{mainB}
\begin{thb}[Curvature Lagrangians]\label{thB}
The natural metric densities of order at most two whose Euler--Lagrange tensors have
order at most three have the following basis.
\begin{enumerate}[label=\textup{(\roman*)}]
\item In every dimension, \(\mathcal L_j|\mu_g|\) for \(0\le 2j\le n\).
\item If \(n=4t\), in the oriented category, also \(I_{t,k}|\mu_g|\) for
\(1\le k\le t\) and \(J_\alpha|\mu_g|\) for \(\alpha\vdash t\).
\end{enumerate}
In case \textup{(ii)}, \(I_{t,0}=(-1)^\nu J_{(t)}\) is already counted.
The null subspace is spanned by the Euler density in even dimension
and the Pontryagin densities when present. It is zero in odd dimension. The equations have order exactly
three if and only if some \(I_{t,k}\), \(k\ge1\), has nonzero coefficient.
\end{thb}

\Needspace{8\baselineskip}
\pdfbookmark[3]{Theorem C. Order reduction}{mainC}
\begin{thc}[Order reduction]\label{thC}
Every natural metric density of finite order whose Euler--Lagrange tensor has order
at most three is variationally equivalent to a unique linear combination of
\[
  \mathcal L_j|\mu_g|\quad (0\le 2j<n),\qquad
  I_{t,k}|\mu_g|\quad(1\le k\le t),
\]
where the second family occurs only for \(n=4t\) in the oriented category.
\end{thc}

Thus the order of the equations bounds the order needed in a natural
variational principle. The bound two is sharp unless the equation is a
constant multiple of \(g^{-1}\), since a natural density of order at most one is
a constant multiple of \(|\mu_g|\). In normal coordinates its scalar
coefficient can depend only on the fixed model metric. Theorem~\ref{thC} does not classify null densities of
arbitrary order.

In particular, writing only the summands allowed in the given dimension,
we have the local formula
\begin{equation}\label{localprinciple}
 \begin{aligned}
 T&=\sum_j b_jL_j+\sum_k d_kH_{t,k}+C_P=\mathcal E(\lambda),\\
 \lambda&=\Big(-2\sum_j b_j\mathcal L_j+\sum_k d_kI_{t,k}\Big)|\mu_g|
                    -2\operatorname{CS}_P(\gamma).
 \end{aligned}
\end{equation}
For the frame-dependent term, \(\mathcal E\) is defined by the
first variation \eqref{cottondef}. Thus \(T\) is the Euler--Lagrange
tensor of a natural density of finite order if and only if \(P=0\).

\subsection{The first new even-dimensional case}
On an oriented Riemannian product of two four-manifolds, let
\(Q_i=I_{1,0}(R_i)\) and \(F_i=I_{1,1}(R_i)\) be the Pontryagin scalar
and the cubic of the \(i\)-th factor. Proposition~\ref{prod} gives
\begin{equation}\label{opening}
      I_{2,1}=F_1Q_2+Q_1F_2,\qquad I_{2,2}=F_1F_2 .
\end{equation}
Formula~\eqref{starform} defines the same quintic and sextic on
\emph{every} oriented eight-manifold. Their variations give the two
odd generators of Theorem~\ref{thA}. On a product of complex projective
planes the first tensor is proportional to the Ricci tensor and the
second to the metric. At distinct curvature scales they separate the
two tangent summands at every point, by \eqref{ends}.

\subsection{Relation to earlier work}
The use of orthogonal and special orthogonal invariants in the theory of
natural operators goes back in particular to Epstein and Stredder
\cite{Ep,Str,KMS}. The third-order problem was studied by Horndeski
\cite{Hor} and, in dimension three, by Lovelock and Aldersley
\cite{Lov76,Ald}. For the additional hypothesis in Horndeski's
variational argument see \cite[Introduction]{AP}.

Daniel J. F. Fox, A. Navarro Garmendia and J. Navarro Garmendia \cite[\mbox{Theorems~A--C} and Corollary~1.2]{FNN} proved
the classification under all local diffeomorphisms in every dimension
and under orientation-preserving ones through dimension four, with
order reduction in those cases. Their tensors have covariant indices
and their \(j\)-th Lovelock tensor differs from ours by the factor
\(2^j\) after indices are lowered. We retain their direct proof of
the principal Helmholtz identity \cite[Proposition~3.1]{FNN} and the
use of polarized jet directions. Here we write the divergence equation
in curvature variables and decompose the resulting polynomials by
changes of their arguments. This gives a common proof for both parities
and replaces the orthogonal vanishing argument of \cite[\S6]{FNN}.

The open part of the classification concerns orientation-odd tensors
in dimensions \(n\ge5\). In dimensions five and six we prove that
there are none. In dimension seven the two generalized Cotton tensors
associated with \(c_2\) and \(c_1^2\) exhaust the odd part. Dimension
eight is the first in which the construction \eqref{starform} gives
new tensors, one from a quintic and one from a sextic.

Aldersley and Horndeski \cite{AH} introduced the generalized Cotton
tensors. Anderson \cite{And,And88} identified them as the metric
variations of Chern--Simons forms. Anderson and Pohjanpelto
\cite[Theorems~1 and~6]{AP} proved local variationality at order three
and stated Anderson's decomposition, in which the invariant polynomial
of the Cotton term is uniquely determined. What remains to be determined
is the contribution from natural Lagrangians. We prove that in dimension
\(4s-1\) it is exactly the span of the Lovelock tensors. In dimension
\(4t\) we construct all the additional tensors and prove the sharp
multiplicity bound for their quadratic terms.

Once the tensors are classified, a scaling argument excludes a nonzero
Cotton term from the variation of a natural density on the full jet
bundle. This gives order reduction. Theorem~\ref{thB} also keeps track
of the null densities, which order reduction alone cannot distinguish.

\subsection{Plan of the proof}
\begin{enumerate}[label=\textup{(\roman*)}]
\item The exterior formula \eqref{eulerpoly} puts each curvature factor
in two of three exterior products. Any two differentiated factors
therefore repeat a covector in one product. This removes the fourth
derivatives. Proposition~\ref{realquad} detects the remaining quadratic
terms in the traces by varying the third jet at the fixed curvature of
a product of complex space forms.
\item The divergence equation forces polynomiality. Its combination
with the principal Helmholtz identity restricts the relevant Young
diagrams to at most three columns. This yields the degree bound
and at most one quadratic coefficient in each admissible curvature
degree (Proposition~\ref{quad}).
\item The terms of bidegrees \((d,2)\) and \((d+3,0)\) in
\((R,\nabla R)\) have the same weight and are coupled by
\eqref{horizontal}. We therefore subtract the \emph{full} tensors
\(H_{t,k}\) matching the quadratic terms. The remaining second-order
and linear terms are separately divergence-free
(Corollary~\ref{subtract}). A polynomial primitive for the linear
term reduces the remaining condition
to a gradient equation on skew endomorphisms (Proposition~\ref{cotton}).
\item The variational conclusions use two separate arguments.
Appendix~\ref{app:null} determines the null curvature Lagrangians.
Lemma~\ref{oddweight} excludes a Cotton term at any finite order.
\end{enumerate}
The logical dependencies are summarized below. Section~\ref{geometry}
is independent of the completeness proof. It includes a product
formula for \(H_{t,t}\) (Proposition~\ref{topproduct}) and a rigidity
result for Einstein four-manifolds (Corollary~\ref{rigidfour}).
\[
\begin{array}{rclcl}
\text{Construction, \S\ref{construct}} &\searrow&&\nearrow&
   \text{Theorem B with Appendix~\ref{app:null}}\\[-2pt]
 &&\text{Theorem A}&&\\[-2pt]
\text{Bounds, \S\ref{classify}} &\nearrow&&\searrow&
   \text{Theorem C with Lemma~\ref{oddweight}}
\end{array}
\]

\subsection{Conventions and elementary reductions}\label{conventions}
We use \(\sharp,\flat\) to raise and lower indices with \(g\).
The inner product of \(p\)-forms is
\(\inner{\alpha}{\beta}=\alpha_{i_1\ldots i_p}\beta^{i_1\ldots i_p}/p!\),
and \(\alpha\w\star\beta=\inner{\alpha}{\beta}\mu_g\).
Both \(\odot\) and \(\Sym_{ab}\) use averaged symmetrization.
We use ordered index sums, also for symmetric arrays. For example, if
\(X=g_{(2)}\) is the array of second derivatives of the metric, then
\[
 D_X f[Z]=\sum_{a,b,i,j}\frac{\partial f}{\partial g_{ab,ij}}Z_{ab,ij},
 \qquad
 \frac{\partial f}{\partial g_{ab,ij}}
 =\frac{\partial f}{\partial g_{ba,ij}}
 =\frac{\partial f}{\partial g_{ab,ji}} .
\]
Thus the derivative is represented by its symmetric array. The notation
\(\partial_g f[h]\) holds the \emph{covariant} tensor \(R_{abcd}\)
fixed, including when \(f\) uses the inverse metric or the volume form.

\begin{lem}[Polarization]\label{polar}
We normalize a symmetric polarization by its value on the diagonal.
The arrays \(u^2\otimes p^j\), with \(u^2=u^{\otimes2}\) and
\(p^j=p^{\otimes j}\), span
\(\Sym^2 V^*\otimes\Sym^j V^*\). To test a multilinear identity on
linear images of such arrays it suffices to test these generators in
each argument.
\end{lem}
\begin{proof}
The coefficient of \(t_1\cdots t_j\) in
\((\sum_i t_i p_i)^j\) is \(j!\,p_1\odot\cdots\odot p_j\).
It lies in the span of pure powers by interpolation. Apply this to
both factors and then use multilinearity.
\end{proof}

\begin{lem}[Reflection]\label{reflection}
An orthogonally equivariant scalar expression transforming by the
determinant character and depending continuously on fewer than \(n\)
covectors vanishes. Tensor outputs may be tested by including the
covectors paired with their free indices in this count.
\end{lem}
\begin{proof}
A generic list spans a proper nondegenerate subspace. Reflection in
a nonisotropic line of its orthogonal complement fixes the list and
changes the sign of the value. Continuity removes the genericity
assumption.
\end{proof}

\begin{lem}[Change of signature]\label{signature}
Polynomial identities in curvature jets and test tensors formed by
contraction with a fixed metric, its inverse and the same numbers of
volume forms and inverse volume forms in every term transfer between signatures. The same applies
to linear independence when the expressions acquire a common nonzero
factor. The dimensions of the orthogonal and special orthogonal
invariant spaces in these tensor representations are independent of
signature.
\end{lem}
\begin{proof}
At a fixed metric, a polynomial identity on the real tensor spaces
persists on their complexifications. Multiplying the \(\nu\) negative
basis vectors of a pseudo-orthonormal frame by \(i\) gives a complex
Euclidean frame. In this frame \(\mu_g\) has value \(i^\nu\), and its
reciprocal has the inverse factor. The Hodge operator acquires
\(i^\nu\) by its defining identity. In \eqref{starform} the resulting
factor is \((-1)^\nu i^{3\nu}=i^{-3\nu}\), precisely that of three
inverse volumes. These factors are nonzero and the substitutions are
invertible. The algebraic Bianchi identities are preserved.

For invariant spaces, invariance under the real identity component
implies invariance under its complexified Lie algebra and hence under
the connected complex special orthogonal group. A real reflection
supplies the other component for the full group. Taking real and
imaginary parts recovers the real invariant spaces.
\end{proof}

\section{The Euler--Lagrange tensors in dimension \texorpdfstring{\(4t\)}{4t}}\label{construct}

We prove that the curvature polynomials \(I_{t,k}\) in
\eqref{starform}, \(1\le k\le t\), give \(t\) independent equations
of order exactly three. Three copies of the exterior algebra play
two roles in the construction.
Every curvature factor uses two copies, so two differentiated factors
necessarily share one. This will eliminate the fourth derivatives of
the metric. Rotating the three copies will relate all the scalars
\(I_{t,k}\) to \(I_{t,t}\), and then give a formula for the trace
of \(H_{t,k}\). Throughout this section \(n=4t\).

\subsection{Three exterior products}

At a point put \(V=T_xM\). Our curvature convention is
\[
 R_{abcd}=g(e_a,R(e_c,e_d)e_b),\qquad
 R(X,Y)=[\nabla_X,\nabla_Y]-\nabla_{[X,Y]} .
\]
Thus \(R\) is a symmetric double two-form. In the double-form calculus
\cite{Labbi}, the metric \(g\) has bidegree \((1,1)\) and the product
is exterior multiplication in each slot separately. For example, in
a pseudo-orthonormal coframe \(\theta^i\), with
\(\epsilon_i=g(e_i,e_i)\), one has
\[
 \frac{g^j}{j!}=\sum_{|J|=j}\epsilon_J\,\theta^J\otimes\theta^J,\qquad
 \epsilon_J=\prod_{i\in J}\epsilon_i .
\]
Here \(J\) is increasing and \(\theta^J\) is the corresponding exterior
monomial. Since \(\langle\theta^J,\theta^K\rangle=\epsilon_J\delta_{JK}\),
this double form acts as the identity on \(j\)-forms.

In \((\Lambda V^*)^{\otimes3}\) we again multiply separately in each
slot. The subscripts \(ij\) place a double form in slots \(i,j\), with
the unit in the unused slot. For instance,
\[
 R=\sum_\alpha X_\alpha\otimes Y_\alpha
 \quad\Longrightarrow\quad
 R_{13}=\sum_\alpha X_\alpha\otimes1\otimes Y_\alpha .
\]
Let \(\Top\) extract the coefficient of \(\mu_g^{\otimes3}\) in
tridegree \((n,n,n)\), discarding the other degrees. The three inverse
volume factors change its sign under reversal of the orientation.

\begin{lem}[Trace and exterior multiplication]\label{traceproduct}
For symmetric double forms \(E,F,G\) of bidegree \((2t,2t)\),
\[
 (-1)^\nu\tr\big((\star E)(\star F)(\star G)\big)
                   =\Top(E_{12}F_{13}G_{23}).
\]
\end{lem}
\begin{proof}
For \(2t\)-forms put \([X,Y]=(X\w Y)/\mu_g\). Then
\(\star^2=(-1)^\nu\Id\) and
\(\langle X,\star Y\rangle=(-1)^\nu[X,Y]\).
By polarization it suffices to take \(E=X^{\otimes2}\),
\(F=Y^{\otimes2}\), \(G=Z^{\otimes2}\). The operator \(\star E\)
sends \(U\) to \(\langle X,U\rangle\star X\). Consequently the
trace of the composition is
\[
 \langle X,\star Y\rangle\langle Y,\star Z\rangle
 \langle Z,\star X\rangle=(-1)^\nu[X,Y][X,Z][Y,Z].
\]
The three brackets are precisely the three exterior products on the
right. This also explains the factor \((-1)^\nu\) in \eqref{starform}.
\end{proof}

Applying the lemma to \(A,A,D_k\) gives the generating polynomial
\begin{equation}\label{eulerpoly}
 \begin{aligned}
 \mathcal I_t(z)=\sum_{k=0}^t I_{t,k}z^k
     &=\Top\exp(R_{12}+R_{13}+zR_{23}+g_{23}),\\[2pt]
 I_{t,k}
     &=\frac{\Top(R_{12}^{t}R_{13}^{t}R_{23}^{k}g_{23}^{2t-2k})}
                      {(t!)^2k!(2t-2k)!}.
 \end{aligned}
\end{equation}
To check the exponential, note that the four summands commute. The last two
degrees must agree, forcing equal powers of \(R_{12}\) and \(R_{13}\).
The first degree then forces each power to be \(t\).

For example, the two nonconstant coefficients in dimension eight are
\[
 I_{2,1}=\tfrac18\Top(R_{12}^2 R_{13}^2 R_{23}g_{23}^2),
 \qquad
 I_{2,2}=\tfrac18\Top(R_{12}^2 R_{13}^2 R_{23}^2).
\]
The following product rule explains why they give precisely \eqref{opening}.

\begin{prop}[Products]\label{prod}
Let \(V=V'\oplus V''\) be an orthogonal direct sum with the product
orientation. Write \(R'\oplus R''\) for the sum of the pullbacks of
the two algebraic curvatures by the respective projections. Then
\begin{equation}\label{product}
 \mathcal I_{a+b}(z;R'\oplus R'')
      =\mathcal I_a(z;R')\,\mathcal I_b(z;R'')
 \qquad(\dim V'=4a,\ \dim V''=4b).
\end{equation}
If the dimension of a summand is not divisible by four, all the coefficients vanish.
\end{prop}
\begin{proof}
Each term of the exponent in \eqref{eulerpoly} splits as a sum
over the two factors, so the exponential is a product. In a factor of
dimension \(m\), let \(i,j,k,l\) denote the exponents of \(R_{12}\),
\(R_{13}\), \(R_{23}\), \(g_{23}\), respectively. To reach the top
degree in all three slots we need
\[
              2i+2j=2i+2k+l=2j+2k+l=m .
\]
This forces \(i=j=m/4\). When both dimensions are divisible by four,
the two top coefficients multiply with the product orientation.
\end{proof}

In particular, on a product of four-manifolds,
\begin{equation}\label{blocks4}
  \mathcal I_t(z)=\prod_{i=1}^t(Q_i+zF_i),\qquad
  Q_i=I_{1,0}(R_i),\quad F_i=I_{1,1}(R_i).
\end{equation}
This calculation treats product metrics only. To evaluate the full
Euler--Lagrange tensor one must also test variations that mix the
two factors. We do this for the top coefficient in
Proposition~\ref{topproduct}.

The next formula is the double-form expression for the Pontryagin form
(cf.~\cite{Stehney,LabbiP}). We give the normalization, including the sign
in indefinite signature.

\begin{prop}[The Pontryagin coefficient]\label{pontryagin}
The constant coefficient of \(\mathcal I_t\) satisfies
\[
                         I_{t,0}\,\mu_g=(-1)^\nu p_t .
\]
\end{prop}
\begin{proof}
Choose an oriented pseudo-orthonormal coframe as above. Write
\(\Omega^i{}_j=\tfrac12 R^i{}_{jcd}\theta^c\w\theta^d\) and
\(\Omega_{ij}=\epsilon_i\Omega^i{}_j\) with no sum over \(i\).
By pair symmetry,
\[
 R=\sum_{i<j}\Omega_{ij}\otimes(\theta^i\w\theta^j),\qquad
 A=\frac{R^t}{t!}=\sum_{|J|=2t}A_J\otimes\theta^J,\qquad
 A_J=\operatorname{Pf}\big((\Omega_{ij})_{i,j\in J}\big).
\]
The Pfaffian is the signed sum over pairings in the expansion of
\(R^t/t!\). The entries of \((\Omega_{ij})\) lie in the commutative
ring of even forms. Thus the determinant of each principal skew
submatrix is the square of its Pfaffian. Raising the first index
multiplies that minor by \(\epsilon_J\), so the coefficient of
\(z^{2t}\) in \(\det(\Id+z\Omega)\) is
\(p_t=\sum_J\epsilon_J A_J\w A_J\).
In \(\Top(A_{12}A_{13}(g^{2t}/(2t)!)_{23})\), the metric contributes
the same complementary indices in slots two and three. The two
shuffle signs cancel, giving
\[
 I_{t,0}\mu_g=\sum_J\epsilon_{J^c}A_J\w A_J=(-1)^\nu p_t .
\]
\end{proof}

\subsection{Translation by constant curvature}\label{translation}

Let \(K=g^2/2\), the algebraic curvature of sectional curvature one.
Although the metric appears with different powers in \eqref{eulerpoly},
the entire family is determined by the single invariant \(I_{t,t}\).

\begin{prop}[Translation formula]\label{shiftcurv}
At fixed metric one has
\begin{equation}\label{translate}
  I_{t,t}(R+\lambda K)
     =\sum_{d=0}^t(2d+1)!!\,\lambda^d I_{t,t-d}(R).
\end{equation}
Equivalently \(D_RI_{t,0}[K]=0\), and for \(1\le k\le t\),
\begin{equation}\label{adjacent}
 D_R I_{t,k}[K]=(t-k+1)(2t-2k+3) I_{t,k-1}.
\end{equation}
\end{prop}
\begin{proof}
Identify \((\Lambda V^*)^{\otimes3}\) as a vector space with
\(\Lambda(V^*\otimes\R^3)\) by writing the generators of the first,
second and third copies in that order. In the latter algebra generators
from different copies anticommute. Products of curvature factors are
unchanged under this identification, since each factor has even degree
in each copy. Powers of a metric factor do acquire signs.

Write \(\theta_i^a\) for the \(i\)-th copy of \(\theta^a\), and set
\[
 r(R)=\tfrac14\sum_{i<j} R_{abcd}\theta_i^a\theta_i^b\theta_j^c\theta_j^d,
 \qquad u_1(S)=S_{ab}\theta_2^a\theta_3^b
\]
for a symmetric form \(S\), defining \(u_2,u_3\) by cyclic permutation.
The first Bianchi identity eliminates the terms with \(i=j\) in
\[
 r(R)=\tfrac18 R_{abcd}
    \Big(\sum_i\theta_i^a\theta_i^b\Big)
    \Big(\sum_j\theta_j^c\theta_j^d\Big).
\]
The right hand side is invariant under the action of \(\SO(3)\) on
the copies. The triple \(u(S)\) transforms as a vector since its entries
are the coordinates of an alternating pair of copies under
\(\Lambda^2\R^3\simeq\R^3\). Write \([\,\cdot\,]_{\rm top}\) for the
coefficient of the three volumes in order. This functional is invariant
as well, since a change \(A_0\) of the three copies acts on
\(\Lambda^{3n}(V^*\otimes\R^3)\) by \((\det A_0)^n\). Hence
\[
 \Phi_R(x)=\big[\exp\big(r(R)+x\cdot u(g)\big)\big]_{\rm top}
\]
is radial in \(x\in\R^3\). On the first coordinate axis the only
terms reaching the top have exponents \(t,t,t-d,2d\) as in
\eqref{eulerpoly}. Grouping the \(2d\) metric factors by slot
introduces \((-1)^{\binom{2d}{2}}=(-1)^d\), so
\[
 \Phi_R(s,0,0)=
 \sum_{d=0}^t\frac{(-1)^d s^{2d}
 \Top(R_{12}^tR_{13}^t R_{23}^{t-d}g_{23}^{2d})}
 {(t!)^2(t-d)!(2d)!}.
\]
It follows that
\begin{equation}\label{radial}
 \Phi_R(x)=\sum_{d=0}^t(-1)^d |x|^{2d} I_{t,t-d}(R).
\end{equation}

To differentiate in the direction \(g\w S\), observe that
\[
 (g\w S)_{abcd}=g_{ac}S_{bd}-g_{ad}S_{bc}
                      -g_{bc}S_{ad}+g_{bd}S_{ac}.
\]
For slots two and three the four terms give equal contributions.
Interchanging the middle two generators gives
\[
 \begin{aligned}
 \tfrac14(g\w S)_{abcd}\theta_2^a\theta_2^b\theta_3^c\theta_3^d
  &=g_{ac}S_{bd}\theta_2^a\theta_2^b\theta_3^c\theta_3^d\\
  &=-\big(g_{ac}\theta_2^a\theta_3^c\big)
       \big(S_{bd}\theta_2^b\theta_3^d\big)
   =-u_1(g)u_1(S).
 \end{aligned}
\]
Adding the cyclic permutations gives
\begin{equation}\label{uidentity}
                      r(g\w S)=-u(g)\cdot u(S).
\end{equation}
Since \(K=g\w g/2\), differentiation of the exponential gives
\(D_R\Phi_R[K]=-\tfrac12\Delta_x\Phi_R\). In three dimensions
\[
             \Delta_x|x|^{2d+2}=(2d+2)(2d+3)|x|^{2d}.
\]
Comparison in \eqref{radial} gives \eqref{adjacent} and the vanishing
derivative of \(I_{t,0}\). Iteration gives
\(D_R^d I_{t,t}[K,\ldots,K]=d!(2d+1)!!\,I_{t,t-d}\) for
\(0\le d\le t\), and the next derivative is zero. Taylor expansion
now proves \eqref{translate}. Conversely, differentiating
\eqref{translate} in the direction \(K\) on the left is the same as
differentiating in \(\lambda\), so comparison recovers the recurrence.
\end{proof}

For instance the dimension-eight identity is
\[
 I_{2,2}(R+\lambda K)
   =I_{2,2}(R)+3\lambda I_{2,1}(R)+15\lambda^2 I_{2,0}(R).
\]
The odd factors \(3,5,\ldots\) in these coefficients come from the
radial Laplacian in the three variables indexing the exterior copies.

\subsection{Cancellation of the fourth derivatives}

Write \(g_{(j)}\) for the array of ordinary derivatives of order \(j\)
without factorials. At the point in question take coordinates with
\(g_{(1)}=0\) and put \(X=g_{(2)}\), \(B=g_{(3)}\).
For \(u,p\in V^*\) set
\[
 \qel(u,p)=(u\w p)^{\otimes2},\qquad \cel(u,p)=p\otimes \qel(u,p).
\]
The second-derivative part of \(R_{abcd}\) is
\((g_{ad,bc}+g_{bc,ad}-g_{ac,bd}-g_{bd,ac})/2\). The other terms,
quadratic in first derivatives, vanish together with their first
derivatives at the point. Thus \(R\) and \(C=\nabla R\) are given
by the linear maps \(\varrho_2,\varrho_3\) determined on pure arrays by
\begin{equation}\label{jet}
 \begin{aligned}
 R&=\varrho_2 X,   &\varrho_2(u^2\otimes p^2)&=-\tfrac12 \qel(u,p),\\
 C&=\varrho_3 B, &\varrho_3(u^2\otimes p^3)&=-\tfrac12 \cel(u,p).
 \end{aligned}
\end{equation}

\begin{lem}[Fourth-order symbol and quadratic term]\label{eulersymbol}
Let \(f=f(g,R)\) be a smooth natural curvature scalar, viewed as a
function of \(g,X\) at \(g_{(1)}=0\). Its Euler--Lagrange tensor
\(\mathcal E(f)\) has order at most three if and only if, at every
two-jet with \(g_{(1)}=0\),
\begin{equation}\label{diagzero}
         D_X^2 f[h_0\otimes p^2,h_1\otimes p^2]=0
\end{equation}
for all \(h_i\in\Sym^2 V^*\) and \(p\in V^*\). In this case
\(\mathcal E(f)\) is at most quadratic in \(B\). Its second differential
in \(B\) at fixed lower jets, evaluated on \(Z_i=h_i\otimes p_i^3\),
satisfies
\begin{equation}\label{thirdvar}
 \inner{h_0}{D_B^2\mathcal E(f)[Z_1,Z_2]}
  =-2D_X^3 f[h_0\otimes(p_1\odot p_2),h_1\otimes p_1^2,h_2\otimes p_2^2].
\end{equation}
\end{lem}
\begin{proof}
Write \(v=\sqrt{|\det g|}\), \(L=vf\) and let \(D_i\) denote
total differentiation in coordinates. Before setting \(g_{(1)}=0\)
we have
\begin{equation}\label{totalEuler}
 -v\mathcal E(f)^{ab}
   =\frac{\partial L}{\partial g_{ab}}
    -D_i\frac{\partial L}{\partial g_{ab,i}}
    +D_iD_j\frac{\partial L}{\partial g_{ab,ij}} .
\end{equation}
Only the last term can contain \(g_{(4)}\), and it is affine in
that array. Varying \(g_{(4)}\) by \(h_1\otimes p^4\) and contracting
with \(h_0\) gives \(v\) times the left hand side of \eqref{diagzero}.
Fourth powers span by Lemma~\ref{polar}. The symbol can be tested at
\(g_{(1)}=0\) because one can choose such coordinates at any point
and the highest derivative transforms tensorially in the difference
of two jets with identical lower derivatives.

For the quadratic term let \(B_i\) denote the array \(B\) with one
derivative index fixed at \(i\). Both total derivatives must act on
\(X\), so the entire term of degree two on the right of
\eqref{totalEuler}, contracted with \(h_0\), is
\[
 v\sum_{i,j}D_X^3 f
   [h_0\otimes(\dd x^i\odot\dd x^j),B_i,B_j].
\]
For \(B=s Z_1+r Z_2\) one has
\(B_i=s(p_1)_i h_1\otimes p_1^2+r(p_2)_i h_2\otimes p_2^2\).
The two contributions to the coefficient of \(sr\) agree by symmetry.
Dividing by \(-v\) gives \eqref{thirdvar}.
\end{proof}

\subsection{The covariant first variation}

The coordinate calculation detects the order. The following formula
will also allow us to evaluate the tensor on special metrics.

\begin{lem}[First variation of a curvature density]\label{curvvariation}
For a smooth natural scalar \(f(g,R)\) choose any smooth representative
\(P\) of its curvature differential with the pair symmetries
\[
 D_R f[Y]=P^{abcd}Y_{abcd},\qquad
 P^{abcd}=-P^{bacd}=-P^{abdc}=P^{cdab}.
\]
Put \(Q^{ab}=P^{acde}R^b{}_{cde}\).
For the metric variation \(h\) one has
\begin{equation}\label{localvariation}
 \frac{\delta(f|\mu_g|)}{|\mu_g|}
  =-\big(Q^{ab}-\tfrac12 f g^{ab}\big)h_{ab}
                      +2P^{abcd}\nabla_c\nabla_b h_{ad}.
\end{equation}
Consequently
\begin{equation}\label{covariant}
 \mathcal E(f)^{ab}=\Sym_{ab}\big(Q^{ab}-2\nabla_c\nabla_d P^{acdb}\big)
                                -\tfrac12 f g^{ab}.
\end{equation}
\end{lem}
\begin{proof}
Pulling both \(g\) and \(R\) back by \(\Id+s h^\sharp/2\) preserves the
value of \(f\). The metric varies by \(h\), while each of the four
covariant curvature indices contributes \(\tfrac12 Q^{ab}h_{ab}\)
by pair symmetry. It follows that \(\partial_g f[h]=-2Q^{ab}h_{ab}\)
when the covariant tensor \(R\) is held fixed.

For an actual metric variation the connection and curvature satisfy
\[
 \begin{aligned}
  2g_{ae}\dot\Gamma^e_{db}
      &=\nabla_d h_{ab}+\nabla_b h_{ad}-\nabla_a h_{db},\\
  \dot R_{abcd}
      &=h_{ae}R^e{}_{bcd}
       +g_{ae}(\nabla_c\dot\Gamma^e_{db}-\nabla_d\dot\Gamma^e_{cb}).
 \end{aligned}
\]
Contract with \(P^{abcd}\). Skew symmetry in \(c,d\) doubles the
first connection term. Skew symmetry in \(a,b\) kills the term in
\(\nabla_c\nabla_d h_{ab}\) and identifies the other two, giving
\[
 P^{abcd}\dot R_{abcd}
      =Q^{ab}h_{ab}+2P^{abcd}\nabla_c\nabla_b h_{ad}.
\]
Adding the metric derivative and the volume variation gives
\eqref{localvariation}. Two integrations by parts put the derivatives
on \(P\) in the order \(\nabla_b\nabla_c P^{abcd}\), giving
\eqref{covariant} after relabelling and symmetrizing.

Any two representatives differ by a totally alternating four-tensor,
since the first Bianchi identity is the vanishing of the alternation
on pair-symmetric double two-forms. Such a difference contributes
nothing to \(Q\) by the same identity and nothing to the symmetrized
double divergence since it is skew in the two free indices.
\end{proof}

\begin{prop}[Order and bidegrees of the exceptional tensors]\label{oddconstructed}
For \(1\le k\le t\), \(H_{t,k}\) is a natural symmetric divergence-free
tensor of order at most three. For \(\ell=2t+k\) it is a sum of
contractions, using the metric and volume form, of
\begin{equation}\label{twoparts}
                R^{\otimes\ell},\qquad
                R^{\otimes(\ell-3)}\otimes(\nabla R)^{\otimes2}.
\end{equation}
\end{prop}
\begin{proof}
Apply Lemma~\ref{eulersymbol} to \(I_{t,k}\). By polarization we may
take \(h_i=u_i^2\). Each differentiated curvature factor in
\eqref{eulerpoly} inserts the covector \(p\) into two of the three
exterior slots by \eqref{jet}. Any two such pairs intersect, so
some exterior product contains \(p\) twice. This proves
\eqref{diagzero} for every coefficient. Symmetry and naturality follow
from the first variation, and the divergence vanishes by the
diffeomorphism invariance argument at the start of
Section~\ref{inverse}.

Assign weight \(j\) to \(g_{(j)}\) in \eqref{totalEuler}. Each total
derivative raises weight by one, so the resulting tensor has weight
\(2\ell\). At \(g_{(1)}=0\) it is polynomial in \(X,B\), with degree
at most two in \(B\). A monomial of bidegree \((d,m)\) satisfies
\(2d+3m=2\ell\), hence \(m=0\) or \(2\). In geodesic coordinates
\(X,B\) are linear in \(R,\nabla R\), respectively, which gives
\eqref{twoparts}.
\end{proof}

\subsection{Conformal variation and a recurrence for the trace}

The homogeneity of \(I_{t,k}|\mu_g|\) gives an integrated trace identity.
A variable conformal factor reveals the part of the trace which contains
the third derivatives. For \(1\le k\le t\) define \(M_{t,k}\) by
\[
           M_{t,k}^{ab} h_{ab}=D_R I_{t,k}[g\w h].
\]

\begin{prop}[Trace formula]\label{traceformula}
With \(\partial_g\) taken at fixed covariant curvature, one has
\begin{align}
 \tr_g H_{t,k}
      &=k I_{t,k}+\tfrac12\nabla_a\nabla_b M_{t,k}^{ab},\label{traceH}\\
 M_{t,k}^{ab}h_{ab}
      &=(2t-2k+3)\big(\partial_g I_{t,k-1}[h]
                    +\tfrac32(\tr_g h) I_{t,k-1}\big).\label{recM}
\end{align}
In particular \(\tr_g M_{t,k}=2(t-k+1)(2t-2k+3)I_{t,k-1}\).
\end{prop}
\begin{proof}
Under \(g\mapsto c^2g\) the density scales by \(c^{-2k}\).
For \(g_s=e^{2s\phi}g\) the curvature variation is
\(\dot R=2\phi R-g\w\nabla^2\phi\), as follows from the connection
variation above. Thus
\[
 \left.\frac{\dd}{\dd s}\right|_0 I_{t,k}(g_s)|\mu_{g_s}|
   =\big(-2k\phi I_{t,k}-M_{t,k}^{ab}\nabla_a\nabla_b\phi\big)|\mu_g|.
\]
For compactly supported \(\phi\), two integrations by parts in \eqref{EL}
give \eqref{traceH}. The double divergence has no fourth-order
part. Its symbol is \(-2\) times the expression in \eqref{diagzero} with
\(h_0=g\), since \(\varrho_2(g\otimes p^2)=-g\w p^2/2\).

Differentiate \eqref{translate} in \(g\) with \(R\) fixed. The only explicit
metric dependence of \(I_{t,t}\) in \eqref{eulerpoly} is through the three
inverse volumes. Its metric derivative at fixed argument is therefore
\(-\tfrac32(\tr_g h)I_{t,t}\). The argument \(R+\lambda K\) contributes
\(\lambda g\w h\). Consequently
\[
 \sum_{d=0}^t(2d+1)!!\,\lambda^d
 \big(\partial_g I_{t,t-d}[h]+\tfrac32(\tr_g h)I_{t,t-d}\big)
       =\lambda D_R I_{t,t}(R+\lambda K)[g\w h].
\]
Expand the right hand side by differentiating \eqref{translate} in \(R\).
The coefficient of \(\lambda^{t-k+1}\) gives \eqref{recM}.
The final contraction is \eqref{adjacent} with \(g\w g=2K\).
\end{proof}

In particular, on a closed oriented \(M\),
\begin{equation}\label{meantrace}
 \int_M\tr_g H_{t,k}\,|\mu_g|=k\int_M I_{t,k}\,|\mu_g|.
\end{equation}
On a locally symmetric space the equality of the integrands holds
pointwise since \(M_{t,k}\) is parallel. For \(k=1\) the recurrence
involves \(I_{t,0}\), whose density has zero Euler--Lagrange tensor.
This does not make the second term of \eqref{traceH} vanish. In
\eqref{recM} we differentiate the scalar with respect to the metric
while holding the covariant curvature fixed. The next calculation
will detect the resulting quadratic term in \(\nabla R\).

\subsection{Independence of the quadratic terms in the traces}\label{detect}

We shall keep the curvature of a product metric at one point and vary
its third jet. The factors are complex space forms \(X_\lambda\) of
complex dimension two, with complex orientation and holomorphic sectional
curvature \(4\lambda\ne0\). For \(\lambda>0\) take the projective plane
with a scaled Fubini--Study metric. Write \(J\) for the complex structure
and \(\omega(v,w)=g(Jv,w)\), so \(|\omega|^2=2\). Identifying vectors and
covectors, the curvature operator is \cite[Ch.~IX, Prop.~7.3]{KN}
\begin{equation}\label{cpcurv}
 R_\lambda(v\w w)=\lambda\big(v\w w+Jv\w Jw+2\omega(v,w)\omega\big).
\end{equation}
The involution \(v\w w\mapsto Jv\w Jw\) fixes the real \((1,1)\)-forms
\(\R\omega\oplus\Lambda^-\) and negates \(\omega^\perp\cap\Lambda^+\).
Thus \(R_\lambda\) has eigenvalues \(\lambda(6,0,0)\) on \(\Lambda^+\)
and \(\lambda(2,2,2)\) on \(\Lambda^-\). Taking the traces in
\eqref{starform} gives \(6^2-3\cdot2^2=24\) and \(6^3-3\cdot2^3=192\)
as the two numerical coefficients in
\begin{equation}\label{block4}
 P_i(z):=\mathcal I_1(z;R_{\lambda_i})
       =24\lambda_i^2+192\lambda_i^3z
       =24\lambda_i^2(1+8\lambda_i z).
\end{equation}

\begin{prop}[Independence after contraction]\label{realquad}
For \(1\le k\le t\) the terms quadratic in \(\nabla R\) in
\(\tr_g H_{t,k}\) are linearly independent as natural scalars in every
signature. Their respective degrees in \(R\) are \(2t+k-3\).
In Riemannian signature, at the single curvature
\(R=\bigoplus_i R_{\lambda_i}\) with distinct nonzero \(\lambda_i\),
they are independent as quadratic forms on the space \(\cC\) of
algebraic covariant derivatives of curvature.
\end{prop}
\begin{proof}
\emph{The trace test.}
In the \(i\)-th factor choose an oriented orthonormal coframe
\(e^1,\ldots,e^4\), and extend its members by zero on the other factors.
Put
\[
 \begin{aligned}
 u_1&=e^1,& u_2&=e^1+e^2,& p_1&=e^3,& p_2&=e^4,\\
 Z_j&=u_j^2\otimes p_j^3,& Y_j&=u_j\w p_j,&
 h&=p_1\odot p_2 .
 \end{aligned}
\]
Take \(h_0=g\), the full metric, in \eqref{thirdvar}. Each of the
three applications of \(\varrho_2\) contributes \(-1/2\), and
\(\varrho_2(g\otimes h)=-g\w h/2\) by polarization of \eqref{jet}.
Thus, with \(B=g_{(3)}\),
\begin{equation}\label{testM}
 D_B^2(\tr_g H_{t,k})[Z_1,Z_2]
    =\tfrac14 D_R^2\big(M_{t,k}^{ab}h_{ab}\big)
                 [Y_1^{\otimes2},Y_2^{\otimes2}].
\end{equation}
The left side tests the polarization of the quadratic term on the two
directions \(\varrho_3 Z_j\in\cC\).

\emph{Reduction to one factor.}
Although \(g\w h\) has mixed components, \eqref{recM} replaces this
curvature direction by the metric variation \(h\) in the \(i\)-th
factor. Since \(\tr_g h=0\), the right side of \eqref{testM} becomes
\[
 \frac{2t-2k+3}{4}\,[z^{k-1}]\,
 \partial_g\!\left(D_R^2(Q_i+zF_i)[Y_1^{\otimes2},Y_2^{\otimes2}]\right)[h]
                       \prod_{j\ne i}P_j(z)
\]
by \eqref{blocks4}. Here all covariant curvature arguments are fixed
during the metric variation. The only metric dependence of \(F_i\) in
\eqref{eulerpoly} is through the three inverse volumes. Their derivatives
along \(h\) vanish, even after curvature differentiation.

\emph{The four-dimensional calculation.}
The two terms obtained by differentiating the two curvature factors of
\(Q_i\) in \eqref{eulerpoly} agree. The first exterior slot gives
\([Y_1,Y_2]\), and the other two give
\(\langle\star Y_1,\star Y_2\rangle\), since \(g_i^2/2\) is the identity
on two-forms. Hence
\[
 D_R^2 Q_i[Y_1^{\otimes2},Y_2^{\otimes2}]
          =2[Y_1,Y_2]\langle Y_1,Y_2\rangle.
\]
The bracket is \(-1\). The pairing equals
\[
 \langle u_1,u_2\rangle\langle p_1,p_2\rangle
  -\langle u_1,p_2\rangle\langle p_1,u_2\rangle=0 .
\]
Only the derivative of \(\langle p_1,p_2\rangle\) contributes. It is
\(-h(p_1^\sharp,p_2^\sharp)=-1/2\), so the metric derivative of the
displayed Hessian is \(1\).

\emph{Independence.}
Let \(A_{ik}\) denote the left side of \eqref{testM} with the test
directions chosen in factor \(i\). Set \(U_i(z)=\prod_{j\ne i}P_j(z)\).
Our calculation gives the matrix
\begin{equation}\label{tracetest}
 (A_{ik})_{i,k=1}^t
 =\big([z^{k-1}]U_i(z)\big)_{i,k=1}^t
   \operatorname{diag}\!\left(\frac{2t-2k+3}{4}\right)_{k=1}^t .
\end{equation}
At \(z=-1/(8\lambda_i)\), only \(U_i\) is nonzero. The \(U_i\) are
therefore independent, and both matrices on the right are invertible.
The degrees in curvature follow from the three differentiations in
\eqref{thirdvar}.

\emph{Change of signature.}
A linear relation valid for every curvature and third jet in a given
signature would hold after complexification. By Lemma~\ref{signature}
the change of frame multiplies the expressions by the same nonzero
factor, so the relation would contradict \eqref{tracetest}.
\end{proof}

\begin{exmp}[A point of zero curvature]\label{zerojet}
On a neighbourhood of the origin in \(\R^4\) take
\[
  g=g_{\rm eucl}
       +\tfrac16(x^3)^3(\dd x^1)^2
       +\tfrac16(x^4)^3(\dd x^1+\dd x^2)^2.
\]
Then \(R(0)=0\), yet \(\tr_g H_{1,1}(0)=3/4\).
In fact \(B(0)=Z_1+Z_2\) in the notation above. Both diagonal tests
in \eqref{thirdvar} vanish by differentiating \eqref{diagzero} once.
The algebraic term of \eqref{twoparts} vanishes at \(R=0\), and the
quadratic term in this dimension is independent of \(R\). Its value is
the mixed derivative \(A_{11}=3/4\) in \eqref{tracetest}.
\end{exmp}

\section{Geometry of the new tensors}\label{geometry}

\subsection{Pointwise independence on a product}

Proposition~\ref{realquad} varied the third jet while fixing the curvature.
On the product metric itself \(\nabla R=0\). The purely algebraic parts
of the tensors already separate the factors in this case.

\begin{prop}[Pointwise independence]\label{pointwise}
On the oriented product \(\prod_{i=1}^t X_{\lambda_i}\) write \(g_i\)
for the metric of the \(i\)-th summand, extended by zero. With both
indices lowered,
\begin{equation}\label{blockeuler}
 \sum_{k=1}^t z^{k-1}H_{t,k}^{\flat\flat}
    =48\sum_{i=1}^t \lambda_i^3
                   \prod_{j\ne i}P_j(z)\,g_i .
\end{equation}
For distinct nonzero \(\lambda_i\), the \(H_{t,k}^{\flat\flat}\)
span the same space at each point as the \(g_i\).
\end{prop}
\begin{proof}
The local isotropy contains \(\Un(2)^t\). Independent sign changes on
the factors exclude mixed terms, and transitivity on the unit sphere
of each factor makes each restriction proportional to \(g_i\).

For any curvature scalar \(I\), take \(P\) in \eqref{covariant} to be its
curvature differential with the algebraic curvature symmetries. It is
parallel here because \(\nabla R=0\). For a parallel variation \(h\)
the term involving \(\nabla^2h\) in \eqref{localvariation} vanishes as
well. Thus before integration we have the pointwise identity
\[
 \left.\frac{\dd}{\dd s}\right|_0 (I|\mu|)(g+sh)
  =-\langle h,\mathcal E(I)\rangle |\mu_g|.
\]
Scale the \(i\)-th metric by \(e^{2s}\), so \(h=2g_i\). Its volume
scales by \(e^{4s}\) and \(\lambda_i\) by \(e^{-2s}\). Including the
volume factor in \eqref{blocks4} therefore replaces \(P_i\) by
\(24\lambda_i^2+192e^{-2s}\lambda_i^3z\). Its derivative at zero is
\(-384\lambda_i^3z\). The pairing with \(-2g_i\) multiplies the
coefficient of \(g_i\) by \(-8\). Cancelling \(z\) yields
\eqref{blockeuler}, since \(H_{t,0}=0\).
At \(z=-1/(8\lambda_i)\) only the \(i\)-th summand survives for
distinct scales, proving the last assertion.
\end{proof}

Write \(S_{t,k}(g)=\int_M I_{t,k}|\mu_g|\) on a closed oriented manifold.
A metric is critical for \(S_{t,k}\) if \(H_{t,k}=0\).
For \(1\le k\le t\), \eqref{meantrace} then gives \(S_{t,k}(g)=0\).
At \(k=0\) every metric is critical, yet \eqref{block4} gives
\(S_{1,0}=24\operatorname{Vol}(\mathbb{CP}^2)>0\) on the projective
plane with its complex orientation and \(\lambda=1\).

Stationarity at fixed volume means that the
first variation vanishes for all variations preserving total volume.
By \eqref{EL} this is equivalent to \(H_{t,k}^{\flat\flat}=c g\) with
\(c\) constant, since the differential of volume is
\(h\mapsto\tfrac12\int_M\tr_g h\,|\mu_g|\).

Since \(\Ric(g_i)=6\lambda_i g_i\), the constant and leading coefficients of
\eqref{blockeuler} give
\begin{equation}\label{ends}
 H_{t,1}^{\flat\flat}=\tfrac13 I_{t,0}\Ric(g),\qquad
 H_{t,t}^{\flat\flat}=\tfrac14 I_{t,t}g .
\end{equation}
Their traces are \(I_{t,1}\) and \(tI_{t,t}\), respectively, in agreement
with \eqref{traceH}. On a compact product of projective planes
\((\lambda_i>0)\), the top functional is stationary at fixed volume for
every choice of scales. The first is stationary at fixed volume precisely
at equal scales, since \(I_{t,0}\) is a nonzero constant here.

\begin{exmp}[Two complex surfaces]\label{cancel}
On the Einstein product \(X_1\times X_1\) we find
\[
          H_{2,1}^{\flat\flat}=1152g,\qquad
          H_{2,2}^{\flat\flat}=9216g .
\]
On \(X_1\times X_{-1}\), with its product complex orientation, we obtain
\[
        I_{2,1}=0,\qquad H_{2,1}^{\flat\flat}=1152(g_1-g_2).
\]
Here the two summands in \eqref{opening} cancel. Varying the relative
scale breaks this cancellation. Both the quintic and the trace of its
Euler--Lagrange tensor vanish identically on this metric, yet the first
variation is nonzero for suitable compactly supported variations.
\end{exmp}

\subsection{The top equation on a product}\label{flat}

The scalar product rule \eqref{product} alone does not determine the
mixed components of the Euler--Lagrange tensor. For the top coefficient
we can account for them by differentiating the three exterior products
before restricting to a product metric.

For an oriented factor \(M\) of dimension \(4a+2\), define a bivector
\(B_M\) and a vector field \(v_M\) by
\begin{equation}\label{productbiv}
 \tfrac12 B_M^{ij}\alpha_{ij}
 =\Top_M\!\left(\alpha_1\exp(R_{12}+R_{13}+R_{23})\right),
 \qquad v_M^j=\nabla_iB_M^{ij}.
\end{equation}
Here \(\alpha\) is any two-form on \(M\), placed in the first slot, and
\(\Top_M\) uses three copies of the volume form of \(M\). Symmetry in
the three slots makes their ordering immaterial.

\begin{prop}[Product formula for the top tensor]\label{topproduct}
Let \(M\times N\) be the metric product of two positive-dimensional
oriented manifolds, of total dimension \(4t\), with the product orientation. Lift all tensors on the factors
to the product, extending by zero in complementary directions.
\begin{enumerate}[label=\textup{(\roman*)}]
\item If \(\dim M=4a\) and \(\dim N=4b\), then
\[
 H_{t,t}=I_{b,b}(N) H_{a,a}(M)+I_{a,a}(M) H_{b,b}(N).
\]
\item If both dimensions are odd, then \(H_{t,t}=0\).
\item If both dimensions are \(2\) modulo \(4\), then
\begin{equation}\label{mixedproduct}
 H_{t,t}=\tfrac32(v_M\otimes v_N+v_N\otimes v_M).
\end{equation}
In this case the product is critical exactly when one of the two vector
fields vanishes identically.
\end{enumerate}
\end{prop}
\begin{proof}
Set \(\mathcal U=\exp(R_{12}+R_{13}+R_{23})\).
For any pair-symmetric double two-form \(Y\), permutation of the slots
gives
\[
 D_R I_{t,t}[Y]=3\Top(Y_{12}\mathcal U).
\]
At the product, \(\mathcal U=\mathcal U_M\mathcal U_N\).
Each curvature factor contributes four degrees to one factor and an
even number to each slot. In particular slot three, untouched by
\(Y_{12}\), cannot reach odd dimension in either factor. In this case
both \(P\) and \(I_{t,t}\) vanish identically on the product, proving
(ii) by \eqref{covariant}.

For even dimensions the number of indices of \(Y\) in \(M\) must be
congruent to \(3\dim M\) modulo four. In (i) this leaves zero or four
indices. By \eqref{product} the resulting tensor \(P\) on each block
is the corresponding curvature derivative on that factor multiplied by
the scalar of the other factor. In \(\nabla_c\nabla_d P^{acdb}\)
both differentiations stay in the same factor as the indices of \(P\),
since the splitting is parallel. The scalar from the other factor is
constant in those directions. Applying \eqref{covariant} block by
block proves (i).

In (iii) two indices of \(Y\) lie in each factor. Each pair must lie
entirely in one factor by evenness of the remaining degrees in its slot.
The two possible assignments, with \eqref{productbiv}, give
\[
 P^{ijkl}=\tfrac34\big(B_M^{ij}B_N^{kl}+B_N^{ij}B_M^{kl}\big).
\]
There is no sign in separating the blocks since all degrees are even.
Here \(I_{t,t}=0\) by Proposition~\ref{prod}, and \(Q^{ab}=0\) in
\eqref{covariant} because each curvature component lies in one factor.
Now \(\nabla_c\nabla_d(B_M^{ac}B_N^{db})=-v_M^a v_N^b\) by skew
symmetry and the product connection. This proves \eqref{mixedproduct}.
If neither field vanishes identically, choose one point of nonvanishing
in each factor. The mixed component at the resulting pair is nonzero.
\end{proof}

\begin{exmp}[Two Riemannian surfaces]\label{surfaceexample}
For two oriented surfaces let \(K_i,\omega_i,J_i\) be their Gauss
curvatures, area forms and positive quarter-turns. In dimension two,
\(R_i=K_i\omega_i^{\otimes2}\), and only \(R_{23}\) contributes to
\eqref{productbiv}. Hence \(B_i=K_i\omega_i^{\sharp\sharp}\), and
\(v_i=J_i\operatorname{grad}K_i\). Formula~\eqref{mixedproduct} reads
\begin{equation}\label{surfaces}
       H_{1,1}=\tfrac32(v_1\otimes v_2+v_2\otimes v_1).
\end{equation}
Although \(I_{1,1}\) vanishes on every such product, a product of connected
surfaces is critical precisely when one factor has constant curvature.
\end{exmp}

\begin{rem}
The mixed term also occurs for every pair of dimensions in
Proposition~\ref{topproduct}(iii). Take \(M=X_1^a\times\Sigma\)
with \(\Sigma\) a connected Riemannian surface of nonconstant Gauss curvature.
In \eqref{productbiv} both indices of \(\alpha\) must lie in \(\Sigma\)
by the same degree count. Thus
\(B_M=192^a K_\Sigma\omega_\Sigma^{\sharp\sharp}\), so \(v_M\) is
nonzero somewhere. Choosing \(N\) in the same manner makes
\eqref{mixedproduct} nonzero.
\end{rem}

\begin{cor}\label{circleproduct}
In every dimension \(4t\) there are closed nonhomogeneous Riemannian
metrics with \(H_{t,t}=0\) and with nonzero Weyl curvature and finite
local isotropy at some point.
\end{cor}
\begin{proof}
Take the product of a circle and a closed oriented \((4t-1)\)-manifold
\(N\). Give \(N\) a metric with nonconstant scalar curvature whose Ricci
tensor has distinct nonzero eigenvalues at a point \(p\). Such a metric
can be obtained by prescribing the second jet at \(p\) and taking a flat
metric in a second coordinate ball. Indeed, the Ricci contraction of
\(g_N\w S\) is \((\dim N-2)S+(\tr S)g_N\), an invertible linear
function of \(S\), so one may prescribe distinct positive eigenvalues.
Local metrics with the prescribed jets can be joined by a partition of
unity. Proposition~\ref{topproduct}(ii) gives the equation.
The product Ricci tensor over \(p\) has simple spectrum, so its orthogonal
stabilizer is finite. An isometry germ fixing the point is determined
by its differential via the exponential map, so the local isotropy is
finite as well. If the Weyl tensor vanished there, writing
\(R=g\w S\) and using the zero mixed sectional curvatures with the
circle would force \(S|_{TN}\) to be proportional to \(g_N\), contrary
to the choice of Ricci tensor. The nonconstant scalar curvature excludes
homogeneity.
\end{proof}

\subsection{Conformal flatness, isotropy and space forms}

\begin{prop}\label{confflat}
In every signature all locally conformally flat metrics are critical
for all \(S_{t,k}\). Both \(I_{t,k}\) and \(H_{t,k}\) vanish on these
metrics.
\end{prop}
\begin{proof}
Write \(R=g\w S\), where \(S\) is the Schouten tensor. For a positive
definite metric diagonalize \(S\). Every coordinate reflection fixes
\(g,R\), so the odd scalar and the purely algebraic part of
\eqref{twoparts} vanish. Each component of the latter misses a coordinate,
and reflection in that coordinate negates the component.
Lemma~\ref{signature} extends these identities to every signature.

Since the Weyl tensor vanishes identically, the contracted differential
Bianchi identity gives \(\nabla_a S_{bc}=\nabla_b S_{ac}\) in dimension
at least four. Thus \(\nabla S\) is totally symmetric. The differential
term of \eqref{twoparts} contains \(\ell-3\) copies of \(S\) and two of
\(\nabla S\), where \(\ell=2t+k\). Polarize on squares \(u_i^2\) and
cubes \(v^3,w^3\), and evaluate the output on \(x,x\). This uses at
most \((\ell-3)+2+1=\ell\le3t<4t\) covectors, giving zero by
Lemmas~\ref{polar} and~\ref{reflection}.
\end{proof}

\begin{lem}[Local isotropy]\label{isotropy}
Suppose that the local isometries fixing a point induce the full
orthogonal group of a nondegenerate subspace \(W\) of dimension at
least two, acting trivially on \(W^\perp\). Every orientation-odd
natural symmetric two-tensor vanishes there.
\end{lem}
\begin{proof}
For generic \(x\in T^*_pM\) the orthogonal projection of \(x^\sharp\)
onto \(W\) is nonisotropic. Its complement in \(W\) contains a
nonisotropic line. Reflection in this line fixes \(x\) and negates
the value of the tensor on \(x,x\). Continuity and polarization give
the assertion. This applies in particular to warped products with a
space form fibre of dimension at least two.
\end{proof}

\begin{prop}[Order of vanishing at a space form]\label{spaceorder}
For \(1\le k\le t\), regard \(H_{t,k}\) as a smooth function of the metric three-jet at a point.
At the jet of a space form of sectional curvature \(\kappa\), the least
degree of a nonzero homogeneous Taylor term is
\begin{equation}\label{jetsflat}
       \begin{cases}
           2t,&\kappa\ne0,\\
           2t+k-1,&\kappa=0 .
       \end{cases}
\end{equation}
The same assertion holds for \(\tr_g H_{t,k}\).
\end{prop}
\begin{proof}
In geodesic coordinates the full isotropy acts linearly. Test the
\(r\)-th differential on variations having a single jet array
\(u_i^2\otimes p_i^{j_i}\), \(0\le j_i\le3\), and evaluate on \(x,x\).
For \(r<2t\) there are at most \(2r+1<4t\) covectors, so
Lemmas~\ref{polar} and~\ref{reflection} give vanishing. At a flat
metric both \(R\) and \(\nabla R\) vanish, giving the stronger lower
bound \(\ell-1\) by \eqref{twoparts}. Contraction with the varying
metric preserves these lower bounds.

To prove equality, fix \(g_{(0)},g_{(1)}\) and vary the next two jets
to give \(R=\kappa K+sY,\ \nabla R=sZ\) with independent \(Y,Z\)
by \eqref{jet} and Lemma~\ref{pure}. Iterating \eqref{adjacent} gives
\[
 I_{t,k}(\kappa K+X)=\sum_{j=0}^k c_{k,j}\kappa^{k-j}I_{t,j}(X),
 \qquad c_{k,j}=\frac{\prod_{q=j+1}^{k}(t-q+1)(2t-2q+3)}{(k-j)!}.
\]
Differentiate three times in \(X\) as in \eqref{thirdvar} and then put
\(X=sY\). The \(j=0\) term contributes nothing to the quadratic part
because its density is null. For \(j\ge1\) the three derivatives leave
degree \(2t+j-3\) in \(Y\), and the two copies of \(sZ\) supply \(s^2\).
By Proposition~\ref{realquad} the first surviving coefficient, even
after taking the trace, is a nonzero quadratic form in \(Z\) for
suitable \(Y\). An algebraic term independent of \(Z\) cannot cancel
it identically. The first contribution comes from \(j=1\) if
\(\kappa\ne0\), and from \(j=k\) at a flat metric.
\end{proof}

\subsection{The four-dimensional cubic and Einstein metrics}\label{fourgeometry}

In Riemannian dimension four write the curvature operator in the
self-dual and anti-self-dual splitting \(\Lambda^2=\Lambda^+\oplus\Lambda^-\) as
\[
 R=\begin{pmatrix} A_+&Z\\ Z^*&A_- \end{pmatrix},\qquad
 A_\pm=W^\pm+\tfrac{s}{12}\Id,\qquad s=\Scal .
\]
Here \(Z\colon\Lambda^-\to\Lambda^+\) represents the trace-free Ricci
curvature, and \(|W^\pm|^2=\tr((W^\pm)^2)\). The distinction between
operator composition and the product of double forms is important in
this calculation. All powers below are operator powers.

\begin{prop}[The cubic in the Hodge decomposition]\label{cubicblocks}
For either orientation one has
\begin{align}
 I_{1,0}&=|W^+|^2-|W^-|^2,\label{fourpontryagin}\\
 I_{1,1}&=\tr((W^+)^3)-\tr((W^-)^3)+\tfrac{s}{4}I_{1,0}\notag\\
 &\hspace{1.45em}{}-3\tr(W^+ZZ^*)+3\tr(W^-Z^*Z).\label{fourcubic}
\end{align}
If the metric is Einstein, write \(U=\star\circ R\circ R\), identified
with a double two-form. Then
\begin{align}
 H_{1,1}^{ab}
   &=\tfrac14 I_{1,1}g^{ab}
       -\tfrac32\Sym_{ab}\nabla_c\nabla_d U^{acdb},\label{fourEin}\\
 \tr_g H_{1,1}
   &= I_{1,1}+\tfrac34\Delta I_{1,0},
         \qquad \Delta=\nabla^a\nabla_a .\label{fourtrace}
\end{align}
\end{prop}
\begin{proof}
The operator \(\star R\) is obtained by negating the second block row
of \(R\). In \(\tr(\star R^2)\) the two traces involving \(Z\) cancel.
In the trace of \((\star R)^3\) the terms with two off-diagonal factors
are
\(-3\tr(A_+ZZ^*)+3\tr(A_-Z^*Z)\), by cyclicity. Their scalar parts
cancel. Expanding \(\tr(A_+^3)-\tr(A_-^3)\) proves \eqref{fourcubic}.
In particular the two terms containing \(Z\) explain why a term linear
in the Weyl tensor can occur.

At an Einstein metric \(Z=0\) and \(R\) commutes with \(\star\).
Differentiate the full cubic in an arbitrary direction \(Y\) before
using this commutation. Cyclicity gives
\(D_R I_{1,1}[Y]=3\tr(UY)\), so \(P^{abcd}=\tfrac34 U^{abcd}\)
in the ordered-index convention. For any trace-free symmetric \(h\),
the endomorphism \(g\w h\) interchanges the two Hodge summands.
In an eigenbasis of \(h\), complementary pairs have opposite sums of
eigenvalues, proving the assertion. Thus \(M_{1,1}\) annihilates such
\(h\), and testing \(h=g\) gives
\(M_{1,1}=\tfrac32 I_{1,0}g^{-1}\). This proves \eqref{fourtrace}.

The contraction in \eqref{covariant} satisfies
\[
  Q^{ab}h_{ab}=\tfrac32\tr\big((U\circ R)(g\w h)\big),
\]
since contraction of the two middle form indices contributes a
factor two. Again \(U\circ R\) is block diagonal, so this pairing
vanishes on trace-free variations. Homogeneity gives
\(g_{ab}Q^{ab}=3I_{1,1}\). Substitution in \eqref{covariant} proves
\eqref{fourEin}.
\end{proof}

The trace alone gives a rigidity statement for unconstrained critical
metrics. The volume constraint changes the conclusion, as
\eqref{ends} shows for the Fubini--Study metric.

\begin{cor}[Half-conformally flat Einstein metrics]\label{rigidfour}
A closed oriented Riemannian Einstein four-manifold of nonnegative
scalar curvature with \(W^-=0\) or \(W^+=0\) satisfies \(H_{1,1}=0\)
if and only if it has constant sectional curvature on each component.
\end{cor}
\begin{proof}
By reversing orientation we may suppose \(W^-=0\). Write \(W=W^+\).
The Einstein Weitzenböck formula \cite[eq.~(9), \(f=1\)]{LeBrun} gives
\[
        \nabla^*\nabla W+\tfrac{s}{2}W-6W^2+2|W|^2\Id=0 .
\]
Pair with \(W\) and integrate. Since \(\tr W=0\), \eqref{fourcubic}
reduces the resulting identity to
\[
 \int_M I_{1,1}\,|\mu_g|
   =\int_M\left(\tfrac16|\nabla W|^2+\tfrac{s}{3}|W|^2\right)|\mu_g| .
\]
The left side vanishes by \eqref{meantrace} for a critical metric.
Consequently \(W\) is parallel and vanishes where \(s>0\). On a
scalar-flat component the displayed Weitzenböck formula now gives
\(W^2=(|W|^2/3)\Id\). Three real eigenvalues of equal absolute value
cannot sum to zero unless all vanish. Thus the Weyl tensor vanishes,
and the Einstein condition gives constant sectional curvature.
The converse follows from Proposition~\ref{confflat}.
\end{proof}

\subsection{The lowest degree in the Weyl curvature}

We now fix the metric and vary the Weyl component of the curvature
while keeping its Ricci component fixed.

\begin{prop}\label{weylorder}
For \(0\le k\le t\), every term of \(I_{t,k}(g\w S+W)\) contains at
least \(2t-k\) factors of the Weyl curvature \(W\). The term of degree
\(2t-k\) in \(W\) is nonzero for generic \(S,W\), in every signature.
\end{prop}
\begin{proof}
Put \(m=2t-k\) and \(\ell=2t+k\). Allow an arbitrary algebraic curvature
\(Y\) in place of \(W\). Polarize the term of degree \(j\) in \(Y\) on
squares of simple two-forms and the \(\ell-j\) copies of \(S\) on
squares of covectors. By Lemmas~\ref{polar} and~\ref{pure} these tests
suffice. They use \(\ell+j\) covectors, giving zero for \(j<m\) by
Lemma~\ref{reflection}. At degree \(m\) changing \(Y\) by \(g\w T\)
has no effect, since in \(g\w S+s(Y+g\w T)\) this amounts to replacing
\(S\) by \(S+sT\), and the lower coefficients vanish identically.
Thus we may prove sharpness with unrestricted \(Y\).

\emph{Separating the factors.}
Work in Euclidean signature and return to the exterior algebra of
Proposition~\ref{shiftcurv}. For \(x,y\in\R^3\) set
\[
 \Psi(x,y)=\big[\exp\big(r(Y)+x\cdot u(g)+y\cdot u(S)\big)\big]_{\rm top},
 \qquad \Delta_{xy}=\sum_{i=1}^3\partial_{x_i}\partial_{y_i}.
\]
Applying \(\Delta_{xy}\) inserts \(u(g)\cdot u(S)=-r(g\w S)\), so
\begin{equation}\label{mixedexp}
         (e^{-\Delta_{xy}}\Psi)(x,0)=\Phi_{Y+g\w S}(x).
\end{equation}
Split \(V\) orthogonally into \(t\) oriented four-planes with the product
orientation. Take \(g=\bigoplus g_i\), \(S=\bigoplus S_i\) and
\(Y=\bigoplus s_iY_i\), with independent parameters \(s_i\).
Although \(g\w S\) generally has mixed components, \(\Psi=\prod_i\Psi_i\)
because its exponent is a sum of even elements supported on individual
planes. Regrouping the four-dimensional volumes introduces no sign.

\emph{Two four-dimensional calculations.}
Write \(A=|x|^2,\ B=x\cdot y,\ D=|x|^2|y|^2-B^2\).
On the last \(t-k\) blocks take \(S_i=0\) and \(Y_i=R_1\) from
\eqref{cpcurv}. Then \([s_i^2]\Psi_i=-24A\) by \eqref{radial} and
\eqref{block4}. On each of the first \(k\) blocks choose
\[
 S_i=\operatorname{diag}(1,1,0,0),\qquad
 Y_i=\eta^{\otimes2},\qquad \eta=(e^1+e^3)\w(e^2+e^4).
\]
Here \([s_i]\Psi_i\) is a rotation-invariant quartic in \(x,y\), since
one curvature accounts for four of the twelve exterior degrees and
each \(u\) accounts for two. It vanishes for dependent \(x,y\).
In fact after rotation onto the first axis the factors \(u_1\) miss
the first exterior slot, and one curvature cannot fill it.
A rotation-invariant quartic in two vectors is quadratic in their
three inner products \cite{Weyl}. Substituting \(y=cx\) shows that the
quartic has the form \([s_i]\Psi_i=c_i D\).

To compute \(c_i\), apply \eqref{mixedexp} at \(x=0\) on this block.
For \(R_0=g_i\w S_i\) the coefficient of \(s_i\) on the right is
\[
 D_R I_{1,1}(R_0)[Y_i]
       =3\langle\eta,(\star R_0)^2\star\eta\rangle=-6.
\]
Indeed, \((\star R_0)^2\) vanishes on \(e^{12},e^{34}\) and is the
identity on the four remaining basis two-forms, where
\(e^{ab}=e^a\w e^b\). The mixed part \(e^{14}-e^{23}\) of \(\eta\)
is anti-self-dual and has squared norm two.
Since \(\Delta_{xy} D=-4B\) and \(\Delta_{xy}^2D=-12\), the constant
term of \(e^{-\Delta_{xy}}D\) equals \(-6\). Thus \(c_i=1\).

\emph{Nonvanishing.}
The coefficient we need is
\[
  [s_1\cdots s_k s_{k+1}^2\cdots s_t^2]\Psi=(-24)^{t-k} A^{t-k}D^k .
\]
Its degree in \(y\) is \(2k\), and
each application of \(\Delta_{xy}\) lowers that degree by one. Hence
only \(\Delta_{xy}^{2k}/(2k)!\) contributes at \(y=0\). By the product
rule,
\[
 \begin{aligned}
 \Delta_{xy}(A^a B^b D^d)
    ={}&b(2a+b+4d+2) A^a B^{b-1}D^d\\
       &{}-4d^2 A^a B^{b+1}D^{d-1}.
 \end{aligned}
\]
Each term surviving at \(y=0\) must lower \(d\) from \(k\) to zero
and return \(b\) to zero. It therefore uses each summand exactly
\(k\) times and has sign \((-1)^k\). For \(a=t-k\), taking all the
second summands first and then all the first gives the nonzero term
\[
 A^a D^k \ \longmapsto\ (-4)^k(k!)^2 A^a B^k
 \ \longmapsto\ (-4)^k(k!)^3
     \prod_{b=1}^k(2a+b+2)\, A^a .
\]
There is consequently no cancellation. By \eqref{radial}, the power
\(A^{t-k}\) detects precisely \(I_{t,k}\), and the chosen monomial has
total degree \(m\) in the \(s_i\). Lemma~\ref{signature} transfers
nonvanishing to every signature. The complement of the zero set of
this nonzero polynomial is open and dense.
\end{proof}

\section{Classification of the tensors}\label{classify}

We first determine the possible dependence of a tensor on the metric jet.
Write \(C=\nabla R\). The divergence equation forces polynomiality in
\((R,C)\), and a symmetry of the principal symbol then limits the degree
in \(C\) to two. The quadratic terms are counted by the same argument
that gives the degree bound. After subtracting the tensors that realize
these terms, we can treat the constant and linear terms in \(C\) separately.

\subsection{Curvature and its covariant derivatives}

Fix a tangent space \(V\) with metric \(g\), and put \(G=\SO(V,g)\)
in the oriented category and \(G=\OO(V,g)\) otherwise.
Let \(\cR\subset\Sym^2(\Lambda^2 V^*)\) be the space of algebraic
curvature tensors, defined by \(R_{a[bcd]}=0\). Square brackets here
mean alternation. We use the spaces
\[
\begin{aligned}
 \cC&=\{C\in V^*\otimes\cR : C_{[i\,ab]cd}=0\},\\
 \cH&=\{Y\in V^*\otimes\cC : Y_{ijabcd}=Y_{jiabcd}\}.
\end{aligned}
\]
The first condition is the differential Bianchi identity. The second
specifies the kernel of \(\operatorname{alt}_{12}\), which subtracts
the expression with the two derivative indices interchanged.
Recall the elementary tensors \(\qel(u,p)\) and \(\cel(u,p)\) in \eqref{jet}.

\begin{lem}[Elementary curvature directions]\label{pure}
The spaces \(\cR,\cC,\cH\) are spanned respectively by
\[
        \qel(u,p),\qquad \cel(u,p),\qquad p\otimes \cel(u,p)
                              \qquad(u,p\in V^*).
\]
Every pair \((R,C)\in\cR\oplus\cC\) occurs as the curvature and its covariant derivative at a point. At fixed \(R,C\) the possible values of \(\nabla C\) form a translate of \(\cH\).
\end{lem}
\begin{proof}
For \(j=0,1,2\), represent an element of the corresponding space by a curvature-valued polynomial \(S(x)\), homogeneous of degree \(j\) in \(x\in V\), where both derivative slots are evaluated on \(x\) when \(j=2\). This loses no information, since the derivative slots are symmetric by definition of \(\cH\). On polynomial double forms let \(\dd_i\) denote exterior differentiation in the \(i\)-th form slot. The Bianchi identities give \(\dd_1S=\dd_2S=0\). Consider the symmetric bilinear field
\[
                      h(x)(v,w)=S(x)(x,v\,;x,w).
\]
With radial insertion \(\iota_x^i\) in the indicated slot we have
\[
  \dd_2\iota_x^1S=\iota_x^1\dd_2 S+
                   \sum_a\theta^a\w_2\iota^1_{e_a}S=0 ,
\]
where the sum vanishes by the algebraic Bianchi identity and pair symmetry. The radial homotopy identity
\(\dd_i\iota_x^i+\iota_x^i\dd_i\) multiplies a homogeneous form by the sum of its polynomial degree and its exterior degree in slot \(i\). Applying it twice gives
\[
                     \dd_1\dd_2 h=(j+3)(j+2)S .
\]
By Lemma~\ref{polar} the field \(h\) is a sum of fields
\(u^2p(x)^{j+2}\). Applying \(\dd_1\dd_2\) to such a field gives
\((j+2)(j+1)p(x)^j\qel(u,p)\). These tensors satisfy the required
identities since \(p\w u\w p=0\), which proves the spanning assertions.

The Taylor coefficients \(X,B\) in \eqref{jet} can be prescribed independently, so all pairs \((R,C)\) occur. The Ricci identity fixes the alternation of \(\nabla C\) as the curvature action on \(R\). Varying the fourth-order Taylor coefficient along \(u^2\otimes p^4\) changes \(\nabla C\) by \(-p\otimes \cel(u,p)/2\) and preserves the lower jets. These changes span \(\cH\).
\end{proof}

In Schur functor notation, the three spaces are
\(\Sch_{(2,2)}V^*,\Sch_{(3,2)}V^*,\Sch_{(4,2)}V^*\), respectively.
To see this, take \(p,u\) to be the first two basis covectors.
The generators \(p^{\otimes j}\otimes \qel(u,p)\) are highest weight vectors of
weight \((j+2,2)\), since adding a multiple of \(p\) to \(u\)
fixes them. Their general linear orbits span by Lemma~\ref{pure}.
We recall the highest weight convention in Section~\ref{labelmethod}.

\begin{prop}[Reduction to curvature jets]\label{jetcorrespondence}
In any signature the natural symmetric contravariant two-tensors of
order at most three correspond bijectively to smooth \(G\)-equivariant maps
\[
                 F\colon\cR\oplus\cC\longrightarrow\Sym^2 V.
\]
The correspondence restricts to \(G\)-invariant open subsets.
\end{prop}
\begin{proof}
Here is the part of the jet isomorphism theorem \cite[\S1 and Theorem~3]{J} that we
need. In geodesic coordinates determined by an adapted frame, the
Gauss lemma gives \(g_x(x,v)=g_0(x,v)\). Thus the homogeneous terms
\(h_j(x)\) of the metric satisfy \(h_j(x)(x,v)=0\) for \(j>0\).
The first derivatives vanish. In degrees two and three one has
\[
 h_2(x)(v,w)=-\tfrac13 R(x,v\,;x,w),\qquad
 h_3(x)(v,w)=-\tfrac16 C_x(x,v\,;x,w),
\]
where \(C_x\) denotes contraction in the derivative slot at the centre.
In fact, differentiating the radial identity once and twice gives
\[
 (\partial_v h_j)(x,w)=-h_j(v,w),\qquad
 (\partial_v\partial_w h_j)(x,x)=2h_j(v,w)
\]
at the point \(x\). Inserting these equalities into the linear
curvature formula preceding \eqref{jet} and using homogeneity yields
\(-j(j+1)h_j(v,w)/2\) for the radial contraction of the
linearized curvature in direction \(h_j\). The terms quadratic in first
derivatives of the metric vanish to second order at the centre.
This proves the formulas without any positivity assumption.

Thus only the initial frame remains to be chosen, and changing it is
exactly the action of \(G\). Every input occurs by Lemma~\ref{pure}.
Conversely, an equivariant map evaluated in an adapted frame is
independent of that frame and defines a natural tensor.
\end{proof}

\subsection{The divergence equation and polynomiality}
In a frame parallel at a point the divergence is
\[
  \nabla_a T^{ab}=D_RF^{ab}[\nabla_a R]+D_CF^{ab}[\nabla_a C].
\]
The two summands contract the derivative index with one of the
symmetric output indices.
Write \(\iota_p T=T(p,\cdot)\) for the contraction of a contravariant two-tensor. Given \(D\colon E\to\Sym^2V\) and \(Y=\sum_i q_i\otimes y_i\in V^*\otimes E\), put
\[
                         \mathcal A(D,Y)=\sum_i\iota_{q_i}D(y_i).
\]
By the Ricci identity, \((\operatorname{alt}_{12}\nabla C)(v,w)=R(v,w)\cdot R\). Choose a linear right inverse of \(\operatorname{alt}_{12}\) on its image, and let \(\mathcal B(R)\) be the resulting quadratic lift of this curvature action. The choice need not be canonical.

\begin{prop}[Polynomiality]\label{topdegree}
The divergence equation is equivalent to the pair of identities
\begin{align}
  \iota_pD_CF[\cel(u,p)]&=0 ,\label{vert}\\
  \mathcal A(D_RF,C)+\mathcal A(D_CF,\mathcal B(R))&=0 .\label{horizontal}
\end{align}
Every solution on a nonempty connected open subset is the restriction of a
unique polynomial in \(R,C\) satisfying both identities everywhere. In any nonzero bidegree \((d,m)\), where \(m\) counts the factors of \(\nabla R\),
\[
                   m<n,\qquad 2d<\binom{n-m+1}{2}.
\]
\end{prop}
\begin{proof}
In a frame parallel at a point, the chain rule expresses the divergence as the left side of \eqref{horizontal} with \(\nabla C\) in place of \(\mathcal B(R)\). By Lemma~\ref{pure}, independence of the chosen representative of \(\nabla C\) is precisely \eqref{vert}. This proves the equivalence.

Differentiate \eqref{horizontal} in \(C\) along
\(Z=\cel(a,b)=b\otimes \qel(a,b)\). Since the lift depends on \(R\) alone,
the result is
\[
 \mathcal A(D_CD_RF[Z,\cdot],C)
 +\iota_bD_RF[\qel(a,b)]
 +\mathcal A(D_C^2F[Z,\cdot],\mathcal B(R))=0 .
\]
Contract this vector with \(b\). In the first and third terms the
contraction can be moved to the first output index by symmetry.
They vanish by differentiating \(\iota_bD_CF[Z]=0\) with respect
to \(R\) and \(C\), respectively. We are left with
\begin{equation}\label{twozero}
                       D_RF[\qel(a,b)](b,b)=0 .
\end{equation}
By a change of basis in the plane, the same identity holds with \((y,y)\) for any \(y\in\langle a,b\rangle\).

Evaluate \(D_R^d D_C^mF\) on arguments \(\qel(a_j,b_j)\) and \(\cel(u_i,p_i)\). By differentiating \eqref{vert}, the resulting bilinear form on \(V^*\) descends to
\begin{equation}\label{Mm}
                    V^*/\Pi,\qquad \Pi=\langle p_1,\ldots,p_m\rangle.
\end{equation}
By \eqref{twozero} its quadratic form vanishes on the classes of all \(2d\) covectors \(a_j,b_j\). If \(m\ge n\), the quotient is generically zero. Otherwise it generically has dimension \(n-m\). In dimension \(l\) the squares of \(\binom{l+1}{2}\) generic vectors span the symmetric square, as one sees using a basis and its pairwise sums. Thus if either stated bound fails, the differential vanishes for generic choices of these covectors.
Continuity gives vanishing on all such tests, and Lemma~\ref{pure}
and multilinearity then give vanishing on arbitrary arguments.

Every derivative of sufficiently large total order therefore vanishes
throughout the domain. Taylor's formula on each open ball gives a
polynomial there. The polynomials agree on intersecting balls and
hence on the connected domain. The two identities and, on a
\(G\)-invariant domain, equivariance extend by polynomial identity.
Evaluating the derivative bounds for the extension at zero gives
the stated restrictions on bidegrees.
\end{proof}

\begin{lem}[Weights]\label{weights}
Let \(T_{d,m}\) denote the tensor of bidegree \((d,m)\) in \(R,C\)
after polynomial extension. For \(a>0\),
\[
  a^{-2}T_{d,m}(a^{-2}g)=a^{2d+3m}T_{d,m}(g).
\]
For \(T\in\cD_3\) the sum of terms with each fixed weight \(2d+3m\)
is divergence-free.
\end{lem}
\begin{proof}
Rescaling an adapted frame by \(a\) gives an adapted frame for
\(a^{-2}g\). In these frames \(R,C\) acquire factors \(a^2,a^3\)
and the two contravariant frame vectors supply another \(a^2\).
The Levi-Civita connection is unchanged. Taking the divergence and
comparing powers of \(a\) proves the second assertion.
\end{proof}

The two identities \eqref{vert} and \eqref{twozero} apply separately to
each bihomogeneous component. The horizontal identity \eqref{horizontal}
couples different components. Its two terms take \((d,m)\) to
\((d-1,m+1)\) and \((d+2,m-1)\), respectively. In particular a quadratic
term of bidegree \((d,2)\) may require a term of bidegree \((d+3,0)\).
This is precisely the pair of degrees in \eqref{twoparts}.

\subsection{The principal Helmholtz identity}

For a fixed covector \(p\) let
\[
        \sigma(p)\colon\Sym^2 V^*\longrightarrow\Sym^2 V,\qquad
        \sigma(p)h=D_BT[h\otimes p^3]
\]
be the third-order symbol of the linearization of \(T\).
The next lemma follows from local variationality \cite{AP}. We give
the direct argument of \cite[Proposition~3.1]{FNN} since only the
highest-order identity is needed.

\begin{lem}[Skew symmetry of the symbol]\label{helm}
For every natural symmetric divergence-free two-tensor of order at most three,
\[
                  \inner{k}{\sigma(p)h}=-\inner{h}{\sigma(p)k}
              \qquad(h,k\in\Sym^2 V^*).
\]
\end{lem}
\begin{proof}
Let \(L\) be the linearization of the density \(T|\mu_g|\). Write \(L^*\) for its formal adjoint under the integral pairing between tensor densities and metric variations, and put \(J=L-L^*\). The divergence identity gives \(\int\langle\operatorname{Lie}_\xi g,T|\mu_g|\rangle=0\) for compactly supported vector fields \(\xi\). Varying the metric along \(h\), and integrating the Lie derivative of a compactly supported density, gives
\[
 \int\langle\operatorname{Lie}_\xi g,Lh\rangle
   =-\int\langle\operatorname{Lie}_\xi h,T|\mu_g|\rangle
   =\int\langle h,L(\operatorname{Lie}_\xi g)\rangle .
\]
The last equality uses naturality. Thus \(J(\operatorname{Lie}_\xi g)=0\) pointwise. Since the order is odd, the degree-three symbol of \(J\), divided by the metric density, is \(\sigma+\sigma^{\mathsf T}\). Here the transpose uses the evaluation pairing
\(\Sym^2V^*\times\Sym^2V\to\R\). We must show that the sum vanishes.

First take \(g_{(1)}=0\) and suppose that \(\iota_v B=0\) in a derivative slot, for some \(v\ne0\). Near the point choose a quadratic vector field with value \(v\), first derivative zero and
\[
                 \partial_i\partial_j\xi^a=-\partial_v\Gamma^a_{ij}.
\]
Then \(\operatorname{Lie}_\xi g\) vanishes through order two. Its value is zero by construction, its first derivative cancels by differentiated metric compatibility, and its second derivative is just \(\iota_v B\). Holding this vector field and the metric three-jet fixed, vary the fourth derivative of \(g\). The third derivative of \(\operatorname{Lie}_\xi g\) changes by contraction with \(v\), which is onto since the \(p(v)p^3\) span the symmetric cubes. All lower coefficients of \(J\) multiply zero, even if they depend on higher derivatives of the metric. The leading coefficient is fixed, so it must vanish.

It remains to remove the restriction on \(B\). This is where polynomiality is needed.
Differentiating in \(B\) lowers the degree by one, so Proposition~\ref{topdegree}
bounds the degree of the leading coefficient of \(J\) in \(B\) by \(n-2\).
To polarize a homogeneous component of degree \(q\le n-2\), take
\(B_i=h_i\otimes p_i^3\) for \(1\le i\le q\). There is a nonzero common
annihilator of the \(p_i\), hence of every linear combination of the
\(B_i\) in a derivative slot. The preceding argument applies on their
span. Polarization and the spanning property of cubes prove the result.
\end{proof}

\subsection{Polynomial tests and their symmetries}

For a bidegree \((d,m)\) let \(F_{d,m}\) denote the symmetric polarization of the corresponding homogeneous term of \(F\), separately in its two groups of arguments. We test it by
\begin{equation}\label{evaluation}
 \Test=F_{d,m}\big[\qel(a_1,b_1),\ldots,\qel(a_d,b_d)\,;\,
                   \cel(u_1,p_1),\ldots,\cel(u_m,p_m)\big](u_0,u_0).
\end{equation}
By Lemma~\ref{pure}, these scalar polynomials in the covectors determine all the coefficients. The \(p_i\) have degree three each, and all other covectors have degree two. The identities of the previous subsection become symmetries of \(\Test\).

\begin{lem}[Symmetries of the test polynomial]\label{testsym}
For \(m>0\), the polynomial \eqref{evaluation} has the following
properties in addition to symmetry in the \(d\) curvature arguments.
\begin{enumerate}[label=\textup{(\roman*)}]
\item The groups \(\mathfrak S_{m+1}\) and \(\mathfrak S_m\) permuting
the \(u_i\) and the \(p_i\) separately both act by their signs.
Equivalently, the dependence on the \(m+1\) squares
\(u_0^2,\ldots,u_m^2\) is alternating, and so is the dependence on
the \(m\) cubes \(p_1^3,\ldots,p_m^3\).
\item The substitutions
\(u_i\mapsto u_i+\sum_{j=1}^m t_{ij}p_j\), \(0\le i\le m\),
leave \(\Test\) unchanged for every matrix \((t_{ij})\).
\end{enumerate}
\end{lem}
\begin{proof}
Differentiate the skew symmetry in Lemma~\ref{helm} in \(m-1\)
further third-jet directions and polarize in the curvature. Take
\(h=u_i^2,\ k=u_0^2,\ p=p_i\). By \eqref{jet} the same factor
\(-1/2\) occurs on both sides, so exchanging \(u_0\) with \(u_i\)
changes the sign while keeping the \(p_j\) fixed. These transpositions
generate \(\mathfrak S_{m+1}\). Simultaneously exchanging two pairs
\((u_i,p_i)\) leaves \(\Test\) unchanged by symmetry of the polarization
in \(C\), which gives the sign rule for the \(p_i\) alone.

By \eqref{Mm} the output covector \(u_0\) may be changed by any element
of \(\Pi\). Exchanging it with \(u_i\), translating, and exchanging back
proves the same assertion independently for each \(u_i\).
\end{proof}

\subsection{From substitutions to Young diagrams}\label{labelmethod}

To exploit the additions in Lemma~\ref{testsym}, we allow linear
substitutions among the test covectors, independently of changes of
frame in \(V\). We recall the relevant part of general linear duality
\cite{FH,Mac}. The rules for transposing diagrams and taking orthogonal
invariants are collected in Appendix~\ref{app:rep}.

In the representation-theoretic calculations we work over \(\C\) and denote the complexified tangent space by \(V\). A partition \(\lambda\vdash h\) is a weakly decreasing list of nonnegative integers with sum \(h\). Its Young diagram has \(\lambda_i\) boxes in row \(i\). Its width is \(\lambda_1\), its height \(\ell(\lambda)\) is the number of nonempty rows, and its transpose \(\lambda'\) lists the column lengths. We write \((a^b)\) for \(b\) rows of length \(a\).

\lead{Schur functors}
Number the boxes of the diagram from \(1\) to \(h\) and place the factors of \(V^{\otimes h}\) in these positions. Alternate within each column and then symmetrize within each row. The image of this composite is \(\Sch_\lambda V\), up to a canonical identification when the numbering changes. A linear map \(V\to W\) applied to every factor commutes with both operations, and hence induces a map \(\Sch_\lambda V\to\Sch_\lambda W\). A column of length greater than \(\dim V\) gives zero. Otherwise the image is an irreducible polynomial representation of \(\GL(V)\), and these images exhaust the irreducible polynomial representations.

For example, \(\Sch_{(h)}V=\Sym^h V\) and \(\Sch_{(1^h)}V=\Lambda^h V\). The example relevant to curvature is
\[
        \Sym^2(\Lambda^2 V)=\Sch_{(2,2)}V\oplus\Lambda^4 V,
                 \qquad \cR^*=\Sch_{(2,2)}V .
\]
Indeed, total alternation projects onto the second summand, and the first Bianchi identity on a symmetric double two-form is the vanishing of this alternation. Dually, we quotient by the alternating summand.

\lead{Two commuting actions}
For covectors \(x_1,\ldots,x_l\) take a label space \(E\) with basis \(e_1,\ldots,e_l\). The coordinate function \(x_i(v)\) corresponds to \(v\otimes e_i\). Thus the polynomials of degree \(h\) in the list form \(\Sym^h(V\otimes E)\). Replacing \(e_j\) by \(e_j+t e_i\) amounts to substituting \(x_j+t x_i\) for \(x_j\).

Let \([\lambda]\) denote the irreducible representation of the symmetric group on \(h\) letters associated with \(\lambda\). Schur--Weyl duality and the Cauchy formula give
\begin{equation}\label{cauchy}
 \begin{aligned}
 V^{\otimes h}&=\bigoplus_{\lambda\vdash h}\Sch_\lambda V\otimes[\lambda],\\
 \Sym^h(V\otimes E)&=\bigoplus_{\lambda\vdash h}\Sch_\lambda V\otimes\Sch_\lambda E .
 \end{aligned}
\end{equation}
For the second formula, apply the first to \(V\) and to \(E\) and take invariants under simultaneous permutations. The invariant space in \([\lambda]\otimes[\nu]\) has dimension one for \(\lambda=\nu\) and zero otherwise.

Consequently, linear conditions given by substitutions of the test variables can be imposed on \(\Sch_\lambda E\) alone. The dimension of the subspace satisfying them is the multiplicity of the \emph{spatial type} \(\Sch_\lambda V\). This applies to prescribed degrees in each variable and to permutation symmetries, even when the solution space in \(\Sch_\lambda E\) is not preserved by every change of labels.

\lead{Types and highest weights}
A \emph{type} for a block of covectors is the partition indexing
an irreducible component under substitutions within that block.
A \emph{joint type} refers to the general linear group mixing the
entire list. A polynomial may have several types, obtained by projecting
onto the corresponding isotypic components.

A polynomial of multidegree \((h_1,\ldots,h_l)\) has weight \((h_1,\ldots,h_l)\) under diagonal scalings of the labels. If it is also unchanged on adding earlier variables to later ones, it is a highest weight vector. In \(\Sch_\lambda E\) there is a unique highest weight line, and its weight is \(\lambda\) padded with zeros. The degree in any single variable is at most \(\lambda_1\), since each alternating column can contain its label at most once.

\begin{lem}[Consecutive blocks]\label{blocks}
Write \(E=E_1\oplus\cdots\oplus E_b\) in the order of the variables.
Let \(U\) act by adding arbitrary linear combinations of earlier
blocks to variables of later blocks. Append zeros to \(\lambda\)
until it has length \(\dim E\) and cut the list into consecutive
segments \(\lambda^{(i)}\) of lengths \(\dim E_i\). Then, as a
\(\prod_i\GL(E_i)\)-module,
\[
  (\Sch_\lambda E)^U\simeq
       \bigotimes_{i=1}^b\Sch_{\lambda^{(i)}}E_i .
\]
Thus the types of consecutive blocks of a \(U\)-invariant polynomial,
each extended by zeros to the number of variables in that block, must
concatenate to a partition. This partition is the joint type and
has at most \(\dim V\) nonzero entries.
\end{lem}
\begin{proof}
This is the highest weight description of invariants of the unipotent
radical of a parabolic subgroup. Here it follows directly from
\eqref{cauchy}. The block diagonal group normalizes \(U\), so the fixed
space in \(\Sch_\lambda E\) is a module for that group. A highest
weight vector of any irreducible summand is fixed by all earlier-to-later
additions inside the blocks. Together with \(U\) these generate all
upper unitriangular substitutions. Thus each summand contributes a
highest weight vector to the unique highest weight line of \(\Sch_\lambda E\).
Conversely that line is fixed by \(U\), so complete reducibility gives
exactly one summand. Its highest weights are the indicated restrictions
of \(\lambda\). The bound on height follows from \(\Sch_\lambda V\)
in \eqref{cauchy}.
\end{proof}

\begin{exmp}[The quadratic term in dimension four]\label{fourtest}
Take \(m=2,d=0,n=4\), with blocks \((p_1,p_2)\) and \((u_0,u_1,u_2)\).
For independent \(p_1,p_2\), Lemma~\ref{testsym} makes the test an
alternating trilinear form on the symmetric square of the plane
\(V^*/\Pi\). This symmetric square is three-dimensional. Put
\[
  D_{ij}=\frac{p_1\w p_2\w u_i\w u_j}{\mu_g}.
\]
The polynomial \(D_{01}D_{12}D_{20}\) has the prescribed symmetries
and is nonzero when the three projected vectors span distinct lines.
It spans the alternating trilinear forms for each fixed independent
pair \(p_1,p_2\).

To see why there is only one possible constant multiplier, observe
that the block of three \(u_i\) has type \((3,3,0)\). Indeed the
alternating forms on three squares in a plane give the determinant
of the symmetric square, which is the cube of the determinant
on the plane. The Cauchy formula for the three labels gives the
same type. The preceding block has six boxes and two rows whose
last length is at least three, so it has type \((3,3)\), with a
one-dimensional label representation. The joint type is
\((3,3,3,3)\), the cube of the determinant on \(V\). It follows
that the whole test is a constant multiple of the product above.

This is the determinant test of \cite[Proposition~5.1]{FNN}.
We compute its coefficient for \(H_{1,1}\) in our normalization. Write
\(X_i=u_i\w p_i\), \(Y_i=u_0\w p_i\) for \(i=1,2\), and
\(Z_i=u_i^2\otimes p_i^3\). The first argument on the right of
\eqref{thirdvar} maps under \(\varrho_2\) to \(-Y_1\odot Y_2/2\).
In \(\Top(R_{12}R_{13}R_{23})\) the six assignments of the
three arguments contribute equally by symmetry of the slots. Since
\(Y_i\w X_i=0\), only one of the two terms in \(Y_1\odot Y_2\)
survives. Using the bracket of Section~\ref{construct}, we obtain
\[
\begin{aligned}
 \tfrac12 \Test
 &=\inner{u_0^2}{D_B^2 H_{1,1}[Z_1,Z_2]}\\
 &=-2(-\tfrac12)^3\,\tfrac{6}{2}
    [Y_2,X_1][Y_1,X_2][X_1,X_2]
 =-\tfrac34 D_{01}D_{12}D_{20}.
\end{aligned}
\]
The factor \(1/2\) on the left comes from differentiating a quadratic
form twice and using \eqref{jet} in both arguments. Thus the
multiplier for \(\Test\) is \(-3/2\). The multiplier \(-3/4\) for
the mixed derivative agrees with \cite[eq.~(5.7)]{FNN}, since
\(I_{1,1}\) is \((-1)^\nu\) times the cubic of \cite[eq.~(5.3)]{FNN}.
\end{exmp}

\subsection{The degree bound in the third jet}
\begin{prop}[Degree in \(C\)]\label{boundrank2}
If \(m>0\) and \(F_{d,m}\ne0\), the only possibilities for the
two blocks in \eqref{evaluation}, treating the \(a_j,b_j\) as
parameters, are
\[
\begin{array}{c@{\qquad}ccc}
m & (p_1,\ldots,p_m)& (u_0,\ldots,u_m)&\text{joint type}\\
\midrule
1&(3)&(3,1)&(3,3,1)\\
2&(3,3)&(3,3,0)&(3,3,3,3).
\end{array}
\]
In particular every \(T\in\cD_3\) has degree at most two in \(C\).
\end{prop}
\begin{proof}
Apply Lemma~\ref{blocks} to the \(p_i\) followed by the \(u_i\), treating
the curvature labels as parameters. The first type \(\alpha\) has
\(3m\) boxes in at most \(m\) rows, so \(\alpha_m\le3\).
The condition of being quadratic in each \(u_i\) identifies the
coefficient space with \((\Sym^2 V)^{\otimes(m+1)}\). Alternation
selects \(\Lambda^{m+1}(\Sym^2 V)\), so by \eqref{cauchy} the
second type \(\beta\) occurs in this exterior power. Its width
is at least three. Twisting by the sign representation
transposes the diagrams. It exchanges symmetry and alternation within
each pair and leaves alternation of the pairs unchanged
(Appendix~\ref{app:rep}). A diagram of width at most two would thus
give a nonzero summand in
\(\Lambda^{m+1}(\Lambda^2\C^2)=0\). We conclude that
\[
                        3\ge\alpha_m\ge\beta_1\ge3 ,
\]
which forces \(\alpha=(3^m)\). To find the possibilities for \(\beta\) we transpose in \(E=\C^3\). Since \(\dim\Lambda^2 E=3\), the exterior power \(\Lambda^{m+1}(\Lambda^2 E)\) is zero for \(m>2\). Writing \(\delta=\det E\), the two remaining cases are
\[
 \Lambda^2(\Lambda^2 E)=\delta\otimes E,\qquad
 \Lambda^3(\Lambda^2 E)=\delta^2 .
\]
Transposing back gives \(\beta=(3,1)\) and \(\beta=(3,3)\), and concatenation proves the assertion.
\end{proof}

\subsection{Counting the quadratic terms}

Suppose \(m=2\). The first block now has type \((3,3)\). To exploit the
resulting width bound on \emph{all} the remaining variables, we have to
extend the invariance under additions from the \(u_i\) to the curvature
labels. Here both the divergence identities are needed.

\begin{lem}[Translation of the curvature labels]\label{shift}
For \(m=2\), the value of \eqref{evaluation} is unchanged on adding an element of \(\Pi\) to any of the curvature labels \(a_j,b_j\).
\end{lem}
\begin{proof}
Fix one curvature label \(y\) and \(\eta=\lambda_1p_1+\lambda_2p_2\).
Suppress all the other variables and write
\[
               \Test(y+s\eta)=\Test(y)+sG(y)+s^2 \Test(\eta).
\]
When \(y=u_i\) the left side vanishes for every \(s\). Indeed, we may
replace the independent variable \(u_i\) by \(u_i+s\eta\), then move
its square to the output. The resulting output covector is exactly the
curvature label being tested, so \eqref{twozero} applies. It follows that
\(\Test(\eta)=0\) and \(G(u_i)=0\) for \(i=0,1,2\).

Since \(G\) is linear in \(y\), we may add any of the \(u_i\) to \(y\)
in \(G\). Extracting the coefficient of \(s\) commutes with substitutions
among \(u_0,u_1,u_2\). Thus if \(G\ne0\), its type in those three
variables is still \((3,3,0)\) by Proposition~\ref{boundrank2}.
Appending \(y\), of degree one, gives \((3,3,0,1)\), contradicting
Lemma~\ref{blocks}. Concretely, a highest weight vector in the
module generated by \(G\) under substitutions of the \(u_i\) would
be independent of \(u_2\). It would remain invariant under
\(y\mapsto y+u_2\), since the group of additions is normalized by
the substitutions. Linearity in \(y\) then forces that vector to
vanish. Hence \(G=0\).
\end{proof}

\begin{prop}[Quadratic multiplicities]\label{quad}
At bidegree \((d,2)\) the space of possible coefficients is zero without orientation. Its orientation-odd part has dimension at most one, and can be nonzero only for
\[
             n=4t,\qquad d=2t+k-3,\qquad 1\le k\le t .
\]
\end{prop}
\begin{proof}
By Lemma~\ref{pure}, the map from a coefficient \(F_{d,2}\) to its
test polynomial \eqref{evaluation} is injective. We count polynomials
satisfying a subset of the necessary conditions. In particular we need
not decide which of them extend to solutions of \eqref{horizontal}.

\lead{The two blocks of labels}
Write the label space as \(P\oplus Q\), where \(P\) has basis
\(p_1,p_2\) and \(Q\) has the remaining labels
\(u_0,u_1,u_2,a_1,b_1,\ldots,a_d,b_d\).
By Lemmas~\ref{testsym} and~\ref{shift}, we may add arbitrary
linear combinations of the first two variables to each of the others.
The \(P\)-type is \((3,3)\) by Proposition~\ref{boundrank2}.
Hence Lemma~\ref{blocks} gives, for each possible joint type \(\lambda\),
\[
 \lambda=(3,3,\beta),\qquad \beta\vdash 6+4d,\quad \beta_1\le3,
 \qquad
 (\Sch_\lambda(P\oplus Q))^{U}
       \simeq(\det P)^3\otimes\Sch_\beta Q ,
\]
where \(U\) is the group of these additions. The first factor is a
line, with the required sign under interchange of \(p_1,p_2\).
It remains to count the admissible vectors in the second factor.

\lead{Counting the copies of a fixed type}
Let \(M_\beta\subset\Sch_\beta Q\) consist of vectors satisfying the
following conditions on the labels of \(Q\).
\begin{enumerate}[label=\textup{(\roman*)}]
\item The weight in the three \(u_i\) is \((2,2,2)\), and permuting
them acts by the sign.
\item A change of basis \(A\) in any pair \((a_j,b_j)\) acts by
\((\det A)^2\), and permutations of the \(d\) pairs act trivially.
\end{enumerate}
Condition \textup{(i)} is Lemma~\ref{testsym}.
Condition \textup{(ii)} follows from \(\qel(a,b)=(a\w b)^{\otimes2}\)
and the symmetric polarization in \(R\). These substitutions belong
to \(\GL(Q)\), which normalizes \(U\), so the block isomorphism above
intertwines them. By \eqref{cauchy}, the part of the test of type
\(\lambda\) therefore lies in
\[
           \Sch_\lambda V\otimes(\det P)^3\otimes M_\beta .
\]
In particular we must bound \(\dim M_\beta\), even if the spatial
factor contains only one invariant line.

Take an auxiliary space \(W\) of dimension at least \(6+4d\), so that
no partition of this size is lost. Impose \textup{(i)} and \textup{(ii)}
on \(\Sym^{6+4d}(W\otimes Q)\). Decomposing first with respect to all
labels by \eqref{cauchy} and then, independently, by groups of labels
gives the following isomorphism of \(\GL(W)\)-modules.
\[
 \bigoplus_{\beta\vdash 6+4d}\Sch_\beta W\otimes M_\beta
 \ \simeq\
 \Lambda^3(\Sym^2 W)\otimes\Sym^d(\Sch_{(2,2)}W).
\]
Indeed, the three quadratic variables give
\((\Sym^2 W)^{\otimes3}\), whose alternating part is the first factor.
For each pair the character \(\det^2\) singles out precisely the
summand \(\Sch_{(2,2)}W\otimes(\det\C^2)^2\) in degree four.
The ordered bases of the pairs identify their determinant lines,
so interchanging pairs simply interchanges the spatial factors.
Taking invariants gives the symmetric power, interpreted as
\(\C\) for \(d=0\). Thus the multiplicity
of \(\Sch_\beta W\) on the right is exactly \(\dim M_\beta\).
We now retain only \(\beta_1\le3\).

\lead{Transposition and orthogonal invariants}
Transpose the diagrams as in Appendix~\ref{app:rep} and evaluate on
\(E=\C^3\). This preserves the multiplicities of precisely the
diagrams of width at most three. The first factor becomes
\(\Lambda^3(\Lambda^2 E)=(\det E)^2\). The curvature shape
\((2,2)\) is self-transpose and
\[
 \Sch_{(2,2)} E=\Sym^2(\Lambda^2 E)
              =(\det E)^2\otimes\Sym^2(E^*).
\]
The two initial rows of \(\lambda\) add two full columns to
\(\beta'\), so \(\Sch_{\lambda'}E=(\det E)^2\otimes\Sch_{\beta'}E\).
Including this factor and using \eqref{little}, we obtain
\[
 \bigoplus_{\substack{\beta\vdash 6+4d\\\beta_1\le3}}
       \Sch_{(3,3,\beta)'}E\otimes M_\beta
 \ \simeq\
 (\det E)^{2d+4}\otimes
       \bigoplus_{\substack{\rho\vdash d\\\ell(\rho)\le3}}\Sch_{2\rho}(E^*).
\]
The right side is multiplicity-free, so \(\dim M_\beta\le1\) for
every retained \(\beta\). Padding \(\rho\) by zeros and taking the
highest weight gives the column lengths of \(\lambda\), namely
\[
       (2d+4-2\rho_3,\ 2d+4-2\rho_2,\ 2d+4-2\rho_1).
\]
Since the first two rows of \(\lambda\) have length three,
\eqref{orthrule} excludes orientation-independent invariants.
An odd invariant requires exactly \(n\) rows, all odd, hence of
length one or three. The columns must therefore have lengths
\((n,h,h)\). Equality of the last two gives
\(\rho=(a,a,c)\) with \(0\le c\le a\), whence
\[
   d=2a+c,\qquad n=4a+4,\qquad h=2a+2c+4 .
\]
Putting \(t=a+1\) and \(k=c+1\) gives the asserted range.
Conversely, \(n,d\) determine \(a\) and then \(c\), so at most one
diagram survives. For this diagram the label space contributes at
most one copy and \eqref{orthrule} gives a single odd line in
\(\Sch_\lambda V\). This proves the bound.
\end{proof}

\Needspace{9\baselineskip}
For \(n=8\) the two partitions \(\rho\) are \((1,1,0)\) and
\((1,1,1)\). They give \(d=2,3\) respectively. The diagrams below
show the column lengths for the cubic in dimension four and the
quintic and sextic in dimension eight.
\begin{center}
\begingroup\setlength{\unitlength}{5.8pt}\linethickness{0.38pt}
\begin{tabular}{ccc}
\begin{picture}(3,8)
\multiput(0,0)(1,0){4}{\line(0,1){4}}
\multiput(0,0)(0,1){5}{\line(1,0){3}}
\end{picture}
&
\begin{picture}(3,8)
\multiput(0,0)(1,0){2}{\line(0,1){8}}
\multiput(2,2)(1,0){2}{\line(0,1){6}}
\multiput(0,2)(0,1){7}{\line(1,0){3}}
\multiput(0,0)(0,1){2}{\line(1,0){1}}
\end{picture}
&
\begin{picture}(3,8)
\multiput(0,0)(1,0){4}{\line(0,1){8}}
\multiput(0,0)(0,1){9}{\line(1,0){3}}
\end{picture}\\[2pt]
\(\ H_{1,1}:\ (4,4,4)\ \)&
\(\ H_{2,1}:\ (8,6,6)\ \)&
\(\ H_{2,2}:\ (8,8,8)\ \)
\end{tabular}
\endgroup
\end{center}

\begin{rem}[The three exterior slots and the three columns]\label{slotscolumns}
The construction and the multiplicity calculation determine the same
diagram. Put \(h=2t+2k\) and \(q=2t+k=d+3\). Before the metric factors
are inserted in \eqref{eulerpoly}, the curvature factors have degrees
\((n,h,h)\) in the three exterior slots. Multidegree alone does not
identify a Schur summand. To see the identification, set \(E=\C^3\)
and use the skew Cauchy formula
\[
 \Lambda^{4q}(V^*\otimes E)
 =\bigoplus_{\lambda\vdash 4q}\Sch_\lambda V^*\otimes\Sch_{\lambda'}E ,
\]
obtained as in \eqref{cauchy} by taking the sign representation
in place of invariants. The map \(R\mapsto r(R)^q\) in
Section~\ref{translation} is \(\GL(V)\)-equivariant.
Multiplication by \(u_1(g)^{n-h}\) followed by extraction of the top
coefficient is an orientation-odd linear functional on this exterior
power. Applied to \(r(R)^q\) it gives a nonzero numerical multiple of
\(I_{t,k}\) by \eqref{radial}. By \eqref{orthrule}, only diagrams with
\(n\) odd rows can contribute. Width at most three and size \(4q\)
force \(\lambda'=(n,h,h)\). On the copy space,
\[
 \Sch_{\lambda'} E=(\det E)^h\otimes\Sym^{n-h}E .
\]
Its \(\SO(3)\)-fixed line corresponds to the radial polynomial
\(|x|^{n-h}\) in \eqref{radial}.

Finally, at a fixed metric the passage from a degree-\(q\) scalar
in \(R\) to its quadratic test by \eqref{thirdvar} uses only
polarization and the map \(\varrho_2\) of \eqref{jet}. These operations
are \(\GL(V)\)-equivariant on the coefficient space
\(\Sym^q(\cR^*)\), with no further metric contraction. Thus the same
type survives if the test is nonzero. Its nonvanishing, even after
tracing, is the separate assertion of Proposition~\ref{realquad}.
\end{rem}

\begin{cor}[Removing the quadratic terms]\label{subtract}
Every \(T\in\cD_3\) can be written uniquely in the form
\[
       \sum_k d_kH_{t,k}+F_0(R)+F_1(R)[C],
\]
where the sum is absent unless \(n=4t\). Each homogeneous term of
\(F_0\) and of \(F_1[C]\) is divergence-free.
\end{cor}
\begin{proof}
In each bidegree \((d,2)\) allowed by Proposition~\ref{quad},
\eqref{twoparts} and Proposition~\ref{realquad} give a nonzero
quadratic coefficient. It spans the corresponding space. Subtract
the unique linear combination of the \emph{full} tensors \(H_{t,k}\)
matching these coefficients. The remainder is divergence-free and
is affine in \(C\) by Proposition~\ref{boundrank2}. Its terms of
bidegree \((j,0)\) and \((j,1)\) have weights \(2j\) and \(2j+3\),
all distinct. The assertion follows by Lemma~\ref{weights}.
\end{proof}

\subsection{The second-order classification}

We now determine the tensors that depend only on \(g\) and \(R\).
The antisymmetrizations defining \(L_j\) in Section~\ref{intro}
become Gram determinants on the curvature directions \(\qel(a,b)\).
This gives both the divergence identity and the uniqueness argument.

For two lists of covectors of the same length put
\[
                   \Delta(I\,;J)=\det\big(g^{-1}(I_a,J_b)\big).
\]
\begin{lem}[Polarized Lovelock formulas]\label{lovpolar}
For \(I=(a_1,b_1,\ldots,a_j,b_j)\) the polarizations of the Lovelock
scalar and tensor are
\begin{equation}\label{lovhigh}
 \begin{aligned}
 \mathcal L_j[\qel(a_1,b_1),\ldots,\qel(a_j,b_j)]&=\Delta(I\,;I),\\
 L_j[\qel(a_1,b_1),\ldots,\qel(a_j,b_j)](x,y)&=\Delta(I,x\,;I,y).
 \end{aligned}
\end{equation}
In particular,
\begin{equation}\label{lovtrace}
                  \tr_g L_j=(n-2j)\mathcal L_j .
\end{equation}
\end{lem}
\begin{proof}
Substitute the curvature squares in the two Kronecker determinants
of Section~\ref{intro}. Each antisymmetric pair contributes a factor
two both upstairs and downstairs. The factor \(4^{-j}\) cancels
these factors and leaves the Gram determinants in \eqref{lovhigh}.
For the trace, take \(I\) spanning a nondegenerate \(2j\)-plane.
By orthogonal projection the second determinant is \(\Delta(I\,;I)\)
times the inner product of the projections of \(x,y\) to its
orthogonal complement. Its trace is \((n-2j)\Delta(I\,;I)\).
Polynomiality extends the identity to all lists, and if \(2j>n\)
both determinants vanish.
\end{proof}

\begin{prop}[Lovelock's theorem {\cite{Lov,Rev,N}}]\label{secondorder}
Every natural symmetric divergence-free two-tensor of order at most
two is a unique linear combination of the curvature polynomials
\(L_j\), \(0\le 2j<n\). The same basis works for oriented metrics.
\end{prop}
\begin{proof}
Setting \(C=\cel(a,b)\) in \eqref{horizontal} for a tensor independent of \(C\) gives
\[
               \iota_b D_R F_0[\qel(a,b)]=0 .
\]
Interchanging \(a,b\) gives the same assertion with \(a\), and these identities suffice by Lemma~\ref{pure}. After polarization, a term of degree \(j>0\) evaluated on \(I\) and \(x,x\) is unchanged on adding any member of \(I\) to \(x\), with arbitrary coefficient. The Gram determinant in \eqref{lovhigh} has this invariance by
elementary row and column operations, proving that the \(L_j\) are
divergence-free.

Conversely, the first block of \(2j\) labels has total degree \(4j\). To append the last variable \(x\), of degree two, the last row must have length at least two by Lemma~\ref{blocks}. Thus every row has length two and the combined shape is \((2^{2j+1})\). The label space of the first block contributes a single line, the square of its determinant. By \eqref{orthrule} we get at most one invariant, and no orientation-odd term. This invariant is realized by \(L_j\) exactly when \(2j<n\), as one sees on a pseudo-orthonormal coframe. In degree zero we get only \(g^{-1}\) up to scale, by the orthogonal invariants of one covector. Distinct degrees give independence.

\end{proof}

\subsection{The linear part and its potential}\label{linear}

Let \(T\ne0\) be a symmetric divergence-free term of bidegree
\((N-1,1)\) in \(R,C\), where \(N\ge1\). We will show that
\(n=2N+1\) and that \(N+1\) is the degree of an invariant polynomial
on skew endomorphisms. That degree will be even, say \(2s\), giving
\(n=4s-1\).

Write \(D=\dd^\nabla\), let \(\theta^a\) be the coframe dual to \(e_a\),
and identify the tensor with a vector-valued \((n-1)\)-form by
\[
  \tau^a=T^{ab}\iota_{e_b}\mu_g,\qquad
  \theta^b\w\tau^a=T^{ab}\mu_g .
\]
Then \(D\tau^a=(\nabla_b T^{ab})\mu_g=0\).

\begin{lem}[A curvature potential]\label{potential}
The dimension is odd, \(n\le 2N+1\), and \(T\) is orientation-odd.
There is an orthogonally equivariant vector-valued \((n-2)\)-form
\(U(R)\), homogeneous of degree \(N\), such that
\begin{equation}\label{pot}
                 \tau^a=DU^a .
\end{equation}
\end{lem}
\begin{proof}
The transformation \(-\Id\) fixes \(R\) and the output indices, but
reverses \(C\). In even dimension this precludes any linear term.
In odd dimension it forces \(T\) to be orientation-odd. Testing the
polarization on \(N-1\) curvature squares, one \(\cel(u,p)\) and a
diagonal output argument uses \(2N+1\) covectors. If \(n>2N+1\)
the reflection argument of Lemma~\ref{reflection} would force the
test to vanish. The two orientation signs in \(\tau\) cancel, so
\(\tau\) is orthogonally equivariant.

For a constant metric \(g_0\) and a symmetric field \(h\), set
\(g_s=g_0+sh\). Let \(\mathcal K(h)\) be the linearized curvature
at \(g_0\). Then in the constant frame
\[
 R(g_s)=s\mathcal K(h)+O(s^2),\qquad
 C(g_s)=s\partial\mathcal K(h)+O(s^2).
\]
Freezing the frame, metric and volume at \(s=0\) in the coefficients
of \(\tau\), we obtain
\[
 \tau(g_s)=s^N\tau_{g_0}(\mathcal K(h),\partial\mathcal K(h))+O(s^{N+1}).
\]
The connection matrix is \(O(s)\), so the coefficient of \(s^N\)
in \(D\tau=0\) says that the displayed leading form is closed for
every \(h\). Lemma~\ref{koszul} gives an equivariant primitive
\(U(\mathcal K(h))\) of curvature degree \(N\). At a point this says
\[
 \tau_{g_0}(R,C)=\sum_i \theta^i\w D_R U[C_i]
\]
for \(R=\mathcal K(h)\), \(C_i=\partial_i\mathcal K(h)\). These
values can be prescribed independently by \eqref{jet} and
Lemma~\ref{pure}. Thus the identity holds for all algebraic pairs.
In a frame parallel at a point the right side is exactly \(DU(R)\),
since all metric coefficients are parallel. This proves \eqref{pot}.
\end{proof}

For a vector-valued \((n-2)\)-form \(U\), put
\[
   \sfB^{ab}=\theta^a\w U^b-\theta^b\w U^a,\qquad
   J^b=\sum_a\iota_{e_a}\sfB^{ab}.
\]
The map \(U\mapsto\sfB\) has inverse
\begin{equation}\label{inv}
             U^b=J^b-\tfrac14\theta^b\w\sum_a\iota_{e_a}J^a .
\end{equation}
Indeed, for \(v=\sum_a\iota_{e_a}U^a\) we get \(J^b=U^b+\theta^b\w v\) and \(\sum_b\iota_{e_b}J^b=4v\). Both spaces have dimension \(n\binom n2\).

\begin{prop}[Dimension and form of the potential]\label{linearshape}
One has \(n=2N+1\). On lowering the second output index, \(\sfB\)
is given by
\begin{equation}\label{Qform}
                \sfB=Q_0(\Omega),\qquad
      Q_0\colon\soalg(V,g)\longrightarrow\soalg(V,g),
\end{equation}
where \(\Omega\) is the curvature matrix and \(Q_0\) is an
orthogonally equivariant homogeneous polynomial of degree \(N\).
The evaluation uses exterior multiplication of the form coefficients.
\end{prop}
\begin{proof}
Since \(D\theta=0\), we have \(D\sfB^{ab}=(T^{ab}-T^{ba})\mu_g=0\). Polarize \(\sfB\) on \(\qel(a_i,b_i)\), \(1\le i\le N\). In \(D\sfB=0\) take \(C=b_i\otimes \qel(a_i,b_i)\) and polarize in the other \(N-1\) curvatures. This shows that the wedge product of the polarized value with \(b_i\) vanishes. Interchanging \(a_i,b_i\) gives the same conclusion for \(a_i\). If \(2N>n-1\), a generic list spans \(V^*\), so the \((n-1)\)-form vanishes identically, forcing \(U=T=0\). Thus
\[
                            n=2N+1 .
\]

On independent lists, the polarized value of each output component of \(\sfB\) must now be a multiple of \(\bigwedge_i(a_i\w b_i)\). This multiple is polynomial. Indeed, the coordinates of the exterior product are the maximal minors of the \(n\)-by-\((n-1)\) matrix with columns \(a_i,b_i\). Their greatest common divisor is one, since for each row there is a minor independent of that row. Any denominator of the multiple in lowest terms would divide all the minors.

Each input covector has degree two before division and degree one
afterwards. The quotient is alternating in each pair since the
extracted factor changes sign and the original polynomial is unchanged.
Both factors are symmetric under permutations of pairs. Raising the
first index identifies two-forms with skew endomorphisms. Thus the
quotient is an equivariant symmetric \(N\)-linear map on these
endomorphisms, the polarization of a polynomial \(Q_0\). Evaluating
that polarization on curvature squares restores the exterior product
we divided out. Since curvature squares span \(\cR\), this proves
\eqref{Qform}.
\end{proof}

\begin{prop}[The gradient condition]\label{cotton}
In dimension \(2N+1\), given \(Q_0\) as in \eqref{Qform}, define
\(U\) by \eqref{inv} and \(T\) by \(T^{ab}\mu_g=\theta^b\w DU^a\).
Then \(T\) is symmetric. Its divergence vanishes exactly
when \(Q_0=\operatorname{grad}P\) for an orthogonally invariant homogeneous
polynomial \(P\) of degree \(N+1\), with respect to the pairing
\(\langle X,Y\rangle=-\tr(XY)/2\). The map \(P\mapsto T\) is injective.
\end{prop}
\begin{proof}
The Bianchi identity gives \(D\sfB=0\), hence symmetry. The obstruction to zero divergence is \(D^2U^a=\Omega^a{}_b\w U^b\). Contract the Bianchi identity \(\theta^a\w\Omega_{ab}=0\) with a vector \(v\). Using the definition of \(\sfB\) and the trace pairing, we find
\[
 \langle\iota_v\Omega,Q_0(\Omega)\rangle
       =(\iota_v\Omega_{ab})\w\theta^a\w U^b
       =-v^a\Omega_{ab}\w U^b .
\]
For a gradient the left side is \(\iota_v P(\Omega)\), which is zero by exterior degree.

Conversely, polarize the vanishing of this pairing on \(X_i^{\otimes2}\), with \(X_i=z_{2i}\w z_{2i+1}\) for \(0\le i\le N\). Write \(\widehat Q_0\) for the polarization and put
\[
 b_i=\big\langle X_i,\widehat Q_0(X_0,\ldots,\widehat X_i,\ldots,X_N)\big\rangle .
\]
The vanishing pairing says that
\(\sum_i b_i(\iota_v X_i)\w\bigwedge_{j\ne i}X_j=0\).
For a generic list the \(n+1\) covectors \(z_j\) have a unique
relation up to scale, with all coefficients nonzero. We take
\[
  r_j=(-1)^j\frac{z_0\w\cdots\w\widehat z_j\w\cdots\w z_n}{\mu_g},
  \qquad \sum_{j=0}^n r_j z_j=0 .
\]
Expanding \(\iota_v X_i=z_{2i}(v)z_{2i+1}-z_{2i+1}(v)z_{2i}\)
leaves the two minors with columns \(2i\) and \(2i+1\) omitted,
respectively. Dividing by \(\mu_g\) and varying \(v\) gives
\[
      \sum_{i=0}^N b_i(r_{2i} z_{2i}+r_{2i+1}z_{2i+1})=0.
\]
Thus all the \(b_i\) agree. Polynomiality removes the genericity
restriction. Since simple two-forms span, the multilinear form obtained
by pairing the polarization of \(Q_0\) with one more argument is fully
symmetric. Hence
\[
                P(X)=\frac{\langle X,Q_0(X)\rangle}{N+1}
\]
is invariant with gradient \(Q_0\).

If \(T=0\) then \(DU=0\). The same exterior divisibility argument now
applies to \(U\) itself. Its degree \(2N-1\) is smaller than the number
\(2N\) of independent covectors that must divide it, so \(U=0\).
Polarize \(Q_0(\Omega)=0\) on squares of simple two-forms and cancel their
generically nonzero exterior product. This yields \(Q_0=0\), hence \(P=0\).
\end{proof}

\begin{lem}[Invariant polynomials]\label{invpoly}
In dimension \(n=2N+1\), a nonzero orthogonally invariant homogeneous
polynomial of degree \(N+1\) on skew endomorphisms requires \(N+1=2s\).
The space then has basis \(c_\alpha\), \(\alpha\vdash s\).
\end{lem}
\begin{proof}
By Lemma~\ref{signature} we may work with the Euclidean real form.
Every real skew matrix is orthogonally conjugate to the direct sum of
a zero entry and \(N\) blocks
\(\left(\begin{smallmatrix}0&x_j\\-x_j&0\end{smallmatrix}\right)\).
The blocks can be permuted and their signs changed independently.
Restriction to these matrices is injective on invariants, and its
image consists of symmetric polynomials in the \(x_j^2\). Conversely
every such polynomial occurs, since
\(\det(\Id+zX)=\prod_{j=1}^N(1+z^2x_j^2)\) exhibits the \(c_j\)
as the elementary symmetric functions. They are algebraically
independent. Degree \(N+1\) must be even, and \(N=2s-1\ge s\)
allows all partitions of \(s\). The \(c_j\) are defined over the
reals in every signature, giving the same basis there.
\end{proof}

\subsection{Identification of the Cotton tensors and their traces}

In a local oriented pseudo-orthonormal frame let \(\gamma\) be the
Levi-Civita connection matrix, and set
\[
 \operatorname{CS}_P(\gamma)
 =(N+1)\int_0^1\widehat P(\gamma,\Omega_t,\ldots,\Omega_t)\,\dd t,
 \qquad \Omega_t=t\,\dd\gamma+t^2\gamma\w\gamma .
\]
Here \(\widehat P\) is the polarization of \(P\), of degree
\(N+1=2s\), and there are \(N\) curvature arguments.

\begin{prop}[The intrinsic Cotton tensor]\label{cottonframe}
The tensor in Proposition~\ref{cotton} for \(Q_0=\operatorname{grad}P\)
equals \(C_P\) defined in \eqref{cottondef}. The first variation of
the Chern--Simons integral is independent of the chosen frame for
variations fixed near the boundary. The tensor \(C_P\) has zero trace.
\end{prop}
\begin{proof}
Choose the frame smoothly along the varying metric, keeping it
fixed near the boundary of the coordinate ball. We first have
\[
 \delta\int\operatorname{CS}_P(\gamma)
 = (N+1)\int\widehat P(\dot\gamma,\Omega,\ldots,\Omega)
 =\int\langle\dot\gamma,\sfB\rangle .
\]
Indeed, write \(D_t\) for the covariant exterior derivative of the connection \(t\gamma\). The identities \(\dot\Omega_t=D_t(t\dot\gamma)\), \(D_t\Omega_t=0\) and \(D_t\gamma=\partial_t\Omega_t\) turn the varied integrand, after integration by parts, into \(\partial_t\big(t\widehat P(\dot\gamma,\Omega_t,\ldots,\Omega_t)\big)\) inside the same prefactor.

Write \(\dot\theta_b=(h_{ba}/2+A_{ba})\theta^a\), where \(h=\dot g\)
and \(A_{ba}\) is skew. Differentiating the torsion equation gives
\(\dot\gamma_{ab}\w\theta^a=D\dot\theta_b\). By skew symmetry of
\(\dot\gamma\) and the definition of \(\sfB\),
\[
 \langle\dot\gamma,\sfB\rangle
   =\tfrac12\dot\gamma_{ab}\w\sfB^{ab}
   =D\dot\theta_b\w U^b.
\]
Integrating by parts and using symmetry of \(T\) to eliminate the
contribution \(A_{ba}T^{ba}\), we get
\begin{equation}\label{cottonvariation}
 \delta\int\operatorname{CS}_P(\gamma)
 =\int D\dot\theta_b\w U^b
 =\int \dot\theta_b\w DU^b
 =\tfrac12\int h_{ab} T^{ab}\,\mu_g .
\end{equation}
The right side is intrinsic, since \(U\) was constructed by
equivariant operations from \(Q_0(\Omega)\) and \(T\) from \(DU\).
It also contains no choice of the skew part of the frame variation.
This proves frame independence of the first variation and \(T=C_P\).

The trace identity is the infinitesimal form of conformal invariance
of the Chern--Simons action. For the Riemannian transgression formula
modulo exact forms see \cite[Theorem~4.5]{CS}. Here is the pointwise
calculation valid in every signature.
By Newton's identities \(P\) is a polynomial in traces of even powers.
Its gradient is therefore a sum of odd powers with invariant scalar
coefficients. The first Bianchi identity gives
\(\theta_a\w\sfB^{ab}=0\) for \(\sfB=Q_0(\Omega)\). Expanding
\(\sfB^{ab}=\theta^a\w U^b-\theta^b\w U^a\), this says \(\theta^b\w(\theta_a\w U^a)=0\) for all \(b\). As
\(\theta_a\w U^a\) has degree \(n-1\), it vanishes. Consequently
\[
           (\tr_g C_P)\mu_g=\theta_a\w\tau^a
                         =-\dd(\theta_a\w U^a)=0.
\]
\end{proof}

\subsection{Proof of the classification}

\begin{proof}[Proof of Theorem~\ref{thA}]
Propositions~\ref{jetcorrespondence} and~\ref{topdegree} identify an
arbitrary solution with an equivariant polynomial in \(R,C\).
Lemma~\ref{helm} applies to that polynomial, and
Proposition~\ref{boundrank2} excludes every degree in \(C\) above two.

For the quadratic part, Proposition~\ref{quad} leaves at most one
coefficient for each allowed \(k\) in dimension \(4t\), and none in
any other dimension. Proposition~\ref{oddconstructed} gives natural
divergence-free tensors \(H_{t,k}\) of order at most three in the
required bidegrees. Proposition~\ref{realquad} shows that all these
coefficients occur, even after tracing. By Corollary~\ref{subtract} we may remove the
full tensors and treat the remaining bidegrees individually.

Proposition~\ref{secondorder} identifies the part independent of
\(C\). For each remaining nonzero term linear in \(C\),
Lemma~\ref{potential} and Proposition~\ref{linearshape} give a
curvature potential in dimension \(2N+1\). Proposition~\ref{cotton}
forces its defining polynomial to be a gradient.
Lemma~\ref{invpoly} now gives \(n=4s-1\) and the \(p(s)\) choices
of \(P\). Conversely each such \(P\) gives a symmetric divergence-free
tensor by Proposition~\ref{cotton}, identified with \(C_P\) by
Proposition~\ref{cottonframe}. Injectivity gives independence and
exact order three for every nonzero linear combination. The
quadratic, linear and constant parts have been separated successively,
so these lists together form a basis.
\end{proof}

\begin{proof}[Proof of Corollary~\ref{traceaffine}]
A vanishing trace first eliminates all \(H_{t,k}\), by the independence
of the quadratic terms of their traces in Proposition~\ref{realquad}.
The traces \((n-2j)\mathcal L_j\) of the \(L_j\) are nonzero and of
distinct curvature degrees by Lemma~\ref{lovpolar}. All \(C_P\) have
zero trace by Proposition~\ref{cottonframe}. Finally \eqref{jet}
shows that affine dependence on the third derivatives is equivalent
to vanishing of the quadratic part in \(C\), which eliminates precisely
the \(H_{t,k}\).
\end{proof}

\section{Lagrangians and order reduction}\label{inverse}

For a natural density \(\lambda\) of any finite order and a compactly
supported vector field \(\xi\), naturality and \eqref{EL} give
\[
 \begin{aligned}
  0=\int_D\operatorname{Lie}_\xi\lambda
     &=-\int_D(\nabla_a\xi_b+\nabla_b\xi_a)\,\mathcal E(\lambda)^{ab}|\mu_g|\\
     &=2\int_D \xi_b\nabla_a\mathcal E(\lambda)^{ab}|\mu_g| .
 \end{aligned}
\]
Thus \(\mathcal E(\lambda)\) is divergence-free. It is natural by
uniqueness in \eqref{EL}. If its order is at most three, Theorem~\ref{thA}
applies. There are two issues left. We must determine the kernel at order
two and exclude a Cotton term even when the order of the density is
unrestricted.

\subsection{Curvature densities}

We give the coframe calculation of the classical variation
\cite{Lov,Labbi} to fix the sign and the factor in \eqref{EL}.

\begin{lem}[Variation of the Lovelock scalars]\label{lem:lovvar}
With the conventions of \eqref{EL} and \eqref{lovhigh},
\[
     \mathcal E(\mathcal L_j)=-\tfrac12 L_j\quad(2j<n),\qquad
     \mathcal E(\mathcal L_j)=0\quad(2j=n).
\]
For \(2j=n\) the density \(\mathcal L_j|\mu_g|\) is a nonzero multiple of the Euler density.
\end{lem}
\begin{proof}
Work locally in an oriented pseudo-orthonormal coframe \(\theta^a\). In the second exterior factor use a fixed model vector space with basis \(e_a\). Put
\[
 \Theta=\sum_a\theta^a\otimes e_a,\qquad
 \Psi=\sum_{a<b}\Omega^{ab}\otimes(e_a\w e_b),\qquad
 \Omega^{ab}=\sum_c\Omega^a{}_c\,g^{cb}.
\]
Let \(\epsilon\) evaluate the internal top exterior power by \(\epsilon(e_1\w\cdots\w e_n)=1\). Products are exterior in each factor separately. For \(d=n-2j\) we have
\begin{equation}\label{eq:lovframe}
                  \mathcal L_j\,\mu_g=\epsilon(\Psi^j\Theta^d)/d! .
\end{equation}
Indeed, for \(\qel(p,u)\) the corresponding \(\Psi\) is \((p\w u)\otimes(p^\sharp\w u^\sharp)\). Polarizing the right hand side and expanding \(\Theta^d/d!\) in complementary indices gives precisely the Gram determinant in \eqref{lovhigh}. For \(d=0\) the expression is the Pfaffian contraction up to a nonzero constant.

Choose the moving coframe with \(\dot\Theta=\tfrac12 h^\sharp\Theta\), where \(h^\sharp=g^{-1}h\) acts in the internal factor. This is obtained from the \(g\)-self-adjoint square root of \(g^{-1}g_s\) near the identity, which is defined in every signature by its power series. Write \(D\) for the exterior covariant derivative and \(\dot\gamma\)
for the connection variation, using the same identification of a
skew endomorphism with an internal bivector as for \(\Psi\).
Then \(\dot\Psi=D\dot\gamma\). For \(j>0\), the part of the variation
of \eqref{eq:lovframe} arising from \(\Psi\) is
\[
 \frac{j}{d!}\epsilon((D\dot\gamma)\Psi^{j-1}\Theta^d)
    =\frac{j}{d!}\dd\,\epsilon(\dot\gamma\Psi^{j-1}\Theta^d).
\]
Here \(D\Psi=0\) by Bianchi, \(D\Theta=0\) by the torsion equation,
and \(\epsilon\) is parallel. The primitive has compact support.
This proves the assertion for \(d=0\).
For \(d>0\), test the remaining coefficient at \(h=x\otimes x\), so that \(\dot\Theta=x\otimes x^\sharp/2\). We get
\[
        \frac{\epsilon\big(\Psi^j(x\otimes x^\sharp)\Theta^{d-1}\big)}
                       {2(d-1)!}
            =\tfrac12 L_j(x,x)\,\mu_g .
\]
The complementary expansion adds \(x\) to both lists in the Gram determinant. Squares span the symmetric variations, which gives the formula.
\end{proof}

\begin{lem}[Polynomiality of a curvature Lagrangian]\label{multiaffine}
In an adapted frame let \(f(R)|\mu_g|\) have Euler--Lagrange tensor
of order at most three. On any coordinate box in its curvature domain
whose axes are elementary curvature directions, \(f\) is a polynomial
of degree at most one in each coordinate separately.
\end{lem}
\begin{proof}
At any interior point Lemma~\ref{eulersymbol}, with
\(h_0=h_1=u^2\), gives
\[
                 D^2 f_R[\qel(u,p),\qel(u,p)]=0 .
\]
Choose a basis of \(\cR\) among such squares by Lemma~\ref{pure}.
On every line segment parallel to one of these axes the second
derivative vanishes. Interpolate between two fixed values of the
first coordinate, keeping the others fixed, and repeat in each
coordinate. This gives a single polynomial throughout the box.
\end{proof}

\begin{proof}[Proof of Theorem~\ref{thB}]
In odd dimension the map \(-\Id\) fixes \(R\) and reverses the
orientation. A curvature scalar is consequently orientation-independent
in that dimension, as is its Euler--Lagrange tensor. This excludes every Cotton
contribution in Theorem~\ref{thA}. Subtracting the densities for the
remaining generators by Lemma~\ref{lem:lovvar} and \eqref{starform}
leaves a null curvature density. Theorem~\ref{kernel} in
Appendix~\ref{app:null} identifies it uniquely as a combination of the
Euler and Pontryagin densities. Conversely all the listed densities
qualify. Independence follows by first applying \(\mathcal E\) to a
relation and then using independence in the kernel. The last assertion
follows from Proposition~\ref{realquad}.
\end{proof}

For example, in dimension eight the four odd densities correspond to
\(I_{2,1}, I_{2,2}, J_{(2)}, J_{(1,1)}\). The first two give independent
equations and the last two are null. Proposition~\ref{pontryagin}
explains why \(I_{2,0}\) supplies no fifth generator.

\subsection{Arbitrary finite order}

For a density of higher order the argument with \(-\Id\) fails because
odd jet arrays change sign. The exclusion of a Cotton term follows from
uniqueness in Anderson's decomposition \cite{And,AP}. We give a direct
proof using a single Taylor coefficient of the rescaling considered in
\cite[pp.~193--194]{And88}.

\begin{lem}[An odd-dimensional obstruction]\label{oddweight}
Let \(n\) be odd and let \(\lambda\) be a smooth natural metric density of finite order in the oriented category. For \(a>0\) put
\[
                        \lambda_a(g)=a^n\lambda(a^{-2}g).
\]
Each \(\lambda_a\) is natural. In centred oriented coordinates the
family admits a smooth extension to \(a=0\) with natural Taylor
coefficients. In both \(\lambda_a\) and \(\mathcal E(\lambda_a)\)
the coefficient of \(a^n\) vanishes.
\end{lem}
\begin{proof}
Write \(\lambda=f|\mu_g|\), of order at most \(r\). Constant rescaling commutes with pullback, so \(\lambda_a\) is natural for \(a>0\). The prefactor cancels the scaling of the volume density. In oriented coordinates centred at the point, pulling \(a^{-2}g\) back by \(x\mapsto ax\) yields the metric arrays \(g_{(0)},ag_{(1)},\ldots,a^rg_{(r)}\). By naturality of the scalar,
\[
               \lambda_a(g)=f(g_{(0)},ag_{(1)},\ldots,a^rg_{(r)})|\mu_g|
\]
at the centre. This is smooth in the jet and in \(a\) near zero, since the flat jet lies in the domain. The Taylor coefficients are natural densities, as one sees by differentiating equivariance for \(a>0\) at zero.

To compute the coefficient of \(a^n\) at a given point, choose coordinates with \(g_{(1)}=0\). Its scalar factor is a sum of multilinear Taylor terms in arrays
\[
                   g_{(j_1)},\ldots,g_{(j_l)},\qquad
              j_i\ge2,\qquad j_1+\cdots+j_l=n .
\]
The Taylor forms at the flat jet are \(\SO(g_{(0)})\)-invariant. Test them
on \(u_i^2\otimes p_i^{j_i}\) by Lemma~\ref{polar}.
Since \(n\) is odd, \(2l<n\). As in Lemma~\ref{reflection}, a generic list admits a reflection \(s\)
fixing all \(2l\) covectors. Then \(-s\) preserves
orientation and multiplies the value by \((-1)^{2l+n}=-1\).
It vanishes, and continuity and multilinearity give \([a^n]\lambda_a=0\).
The Euler--Lagrange operator is linear in the density and its total derivatives
commute with taking Taylor coefficients in \(a\). Hence
\([a^n]\mathcal E(\lambda_a)=0\).
\end{proof}

\begin{proof}[Proof of Theorem~\ref{thC}]
By Theorem~\ref{thA}, subtracting the natural densities for the Lovelock
and \(H_{t,k}\) terms leaves a null density unless \(n=4s-1\).
In that case write \(\lambda\) for the remaining density, so that
\(\mathcal E(\lambda)=C_P\). We claim
\[
  \mathcal E(\lambda_a)(g)=a^{-2}C_P(a^{-2}g)=a^n C_P(g).
\]
For the first equality use \eqref{EL}. The variation becomes
\(a^{-2}h\) and the volume factor cancels the prefactor \(a^n\).
For the second equality use Lemma~\ref{weights}. The bidegree of
\(C_P\) is \((2s-2,1)\), of weight \(2(2s-2)+3=4s-1=n\).

Lemma~\ref{oddweight} now forces \(C_P=0\). Uniqueness follows by applying
the Euler--Lagrange operator and using independence in Theorem~\ref{thA}.
\end{proof}

This proves \eqref{localprinciple}. A nonzero generalized Cotton tensor
admits local Lagrangians, but cannot come from a natural metric density
of finite order on the whole jet bundle.

\begin{cor}\label{confaction}
Let \(\lambda\) be a natural metric density of finite order whose Euler--Lagrange
tensor has order at most three. If its integral over every coordinate
ball is invariant under conformal changes supported in the interior,
then \(\lambda\) is null.
\end{cor}
\begin{proof}
Taking \(h=2\phi g\) in \eqref{EL} gives
\(\tr_g\mathcal E(\lambda)=0\) for every metric. By Corollary~\ref{traceaffine}
only a generalized Cotton tensor can remain. Theorem~\ref{thC} excludes
this possibility for a natural density.
\end{proof}

The naturality hypothesis is essential. In a chosen local frame on a ball, the Chern--Simons
action has precisely this conformal invariance. Indeed, along
\(e^{2s\phi}g\) use the initial coframe multiplied by \(e^{s\phi}\).
Its derivative in \eqref{cottonvariation} pairs the Cotton tensor with
a multiple of the metric, hence vanishes for every \(s\).

\subsection{How the domain of the metric jets enters}\label{domains}

The flat jet in Lemma~\ref{oddweight} plays a different role from the
choice of origin in the polynomial calculations. In the latter the
polynomial is already determined on any open ball.

\begin{prop}[Restriction to an invariant open set]\label{openjets}
In a fixed adapted frame let \(G=\SO(V,g)\) in the oriented category
and \(G=\OO(V,g)\) otherwise.
\begin{enumerate}[label=\textup{(\roman*)}]
\item The classification of Theorem~\ref{thA} holds on any nonempty
connected \(G\)-invariant open subset of \(\cR\oplus\cC\).
\item The classification of Theorem~\ref{thB} holds on any nonempty
connected \(G\)-invariant open subset of \(\cR\).
\end{enumerate}
In both cases the classified expressions are restrictions of unique
global polynomial expressions. If the domain is not invariant under
reflection, parity refers to the extension.
\end{prop}
\begin{proof}
An open domain imposes no infinitesimal restrictions on the jets at
any of its points. In (i) every fourth-order prolongation is available.
The proof of Proposition~\ref{topdegree} therefore annihilates every
derivative of sufficiently high order at every point of the domain.
In (ii) Lemma~\ref{multiaffine} gives a polynomial on each sufficiently
small coordinate box. In both cases the local polynomials agree on
overlaps, and connectedness gives one polynomial on the ambient space.
For each element of \(G\) its equivariance is a polynomial identity
holding on an open set. The same applies to the divergence identities
\eqref{vert}--\eqref{horizontal} and to the cancellation condition
\eqref{diagzero}, respectively. All these identities thus hold globally.
Apply the corresponding theorem to the extension. A polynomial relation
on the original open set also extends, proving uniqueness.
\end{proof}

For example, one can restrict either classification to positive scalar
curvature in Riemannian signature. There is no analogous assertion for
Theorem~\ref{thC} on arbitrary invariant open sets.

\begin{exmp}[A natural Cotton Lagrangian on a restricted domain]\label{eigenframe}
In oriented Riemannian dimension three let \(\mathcal U\) be the locus
where the Ricci endomorphism has three distinct eigenvalues. This is a
connected invariant open curvature domain. Indeed, the Ricci contraction
identifies \(\cR\) with the symmetric matrices, and the simple spectrum
locus is the image of the connected space
\(\SO(3)\times\{(r_1,r_2,r_3)\in\R^3:r_1<r_2<r_3\}\)
under orthogonal conjugation of the corresponding diagonal matrices.
We also write \(\mathcal U\) for the inverse image of this locus in
higher jet spaces. In an oriented orthonormal eigenframe ordered by
increasing eigenvalue, set
\[
                   \lambda=-2\operatorname{CS}_{c_1}(\gamma)
\]
using the identification of top forms with densities. Local smooth
choices of the eigenframe differ by diagonal sign matrices of determinant
one. These matrices are locally constant, so the connection transforms
by conjugation alone and the Chern--Simons forms agree exactly.
Isometries preserving the orientation transport such frames. The density
is therefore natural and smooth on \(\mathcal U\).

The eigenframe is a local function of the two-jet, so \(\gamma\) uses
at most the three-jet. In the transgression formula one may replace
\(\dd\gamma\) by \(\Omega-\gamma\w\gamma\), where \(\Omega\) in this
frame uses only the two-jet. Thus \(\lambda\) has order at most three.

\Needspace{10\baselineskip}
To compute its variation, fix an eigenframe on a small ball and vary
the metric with compact support there. For small variations the
eigenvalues stay simple. Project each initial frame vector onto the
corresponding varying eigenline and normalize it in the varying metric.
This gives a smooth oriented eigenframe unchanged off the support.
Thus \eqref{cottondef} applies even though the frame depends on the
two-jet, and gives \(\mathcal E(\lambda)=C_{c_1}\).
The latter is nonzero as an operator on every nonempty open subset by
polynomiality and Theorem~\ref{thA}. Proposition~\ref{openjets}(ii)
excludes a variationally equivalent natural curvature Lagrangian on \(\mathcal U\). Thus the conclusion of Theorem~\ref{thC} fails on this open domain.
\end{exmp}

\section{Further questions}\label{questions}

\lead{Critical metrics}
Does a closed Einstein four-manifold with \(s<0\), \(W^-=0\) and
\(H_{1,1}=0\) necessarily have constant curvature? In the proof of
Corollary~\ref{rigidfour} the two terms in the integral can now cancel.
For the volume-constrained equation \(H_{1,1}^{\flat\flat}=c g\) with
\(c\ne0\), are there closed solutions which are not locally homogeneous?

\lead{Lower coefficients on a product}
Proposition~\ref{topproduct} treats the coefficient with no explicit
metric factors in \eqref{eulerpoly}. For \(k<t\), which differential
conditions on the factors kill the mixed components of \(H_{t,k}\)?
The additional \(g_{23}\) factors change the separate degree counts
that determine the top equation.

\lead{Order four}
At a fixed lower jet, the coefficient of the fifth derivatives in
the divergence gives \(\iota_p D_{g_{(4)}}T[h\otimes p^4]=0\).
As in Proposition~\ref{topdegree}, differentiating in \(n-1\) further
pure directions shows that the \(n\)-th differential vanishes, since
\(n\) generic covectors span \(V^*\). Is the degree bound \(n-1\)
sharp for natural symmetric divergence-free tensors of order four?
The principal symbol of a variational equation of even order is
self-adjoint. The alternation in Lemma~\ref{testsym}, which forces
the degree bound at order three, is therefore unavailable in that form.

\clearpage
\appendix
\section{Representation-theoretic tools}\label{app:rep}

Section~\ref{labelmethod} introduced the action on the labels and
proved Lemma~\ref{blocks}. We collect here the rules for the remaining
multiplicity calculations. Throughout, the ground field is \(\C\).
For Schur functors and the Pieri rules see \cite{FH,Mac}.

\lead{Products and duals}
Pieri's rule for tensoring with \(\Sym^r V\) adds \(r\) boxes in distinct columns, once for each resulting diagram. For \(\Lambda^r V\) the boxes are added in distinct rows. For example, when \(j\ge2\),
\[
 \Sym^j V\otimes\Sym^2 V
     =\Sym^{j+2}V\oplus\Sch_{(j+1,1)}V\oplus\Sch_{(j,2)}V ,
\]
and only the first two summands occur in \(\Sym^{j+1}V\otimes V\).

If \(E\) has dimension \(a\), tensoring with \(\det E=\Lambda^a E\) adds a full column of height \(a\). Dualizing reverses and negates the highest weight. Thus, for \(c\ge\lambda_1\),
\[
 (\det E)^c\otimes\Sch_\lambda(E^*)
          \simeq \Sch_{(c-\lambda_a,\ldots,c-\lambda_1)}E .
\]
This is the complement of the diagram in a rectangle, rotated through a half turn.

\lead{Transposition and the width bound}
To retain only the diagrams of width at most \(a\) in a tensor construction, transpose their shapes and evaluate the resulting construction on \(\C^a\). The reason is that \([\lambda']=[\lambda]\otimes\mathrm{sgn}\) in \eqref{cauchy}. Twisting the permutation action on the tensor positions by the sign exchanges symmetry and alternation within each pair. A transposition of two entire blocks of size \(d\) has sign \((-1)^{d^2}\), so symmetry or alternation among blocks of even size survives unchanged.

For example, \(\Lambda^j(\Sym^2)\) becomes \(\Lambda^j(\Lambda^2)\). Also \(\Sym^d(\Sch_{(2,2)})\) is unchanged, because \((2,2)\) is self-transpose and each block has size four. These rules apply to products, since the sign restricts to the product of the signs on disjoint positions. The calculation takes place on the tensor positions before imposing any dimension bound on \(V\). After transposing back we discard the shapes too tall for \(V\).

\lead{Two multiplicity formulas}
Write \(2\rho=(2\rho_1,2\rho_2,\ldots)\). The Littlewood identities \cite[Ch.~I, \S5]{Mac} give
\begin{equation}\label{little}
 \Sym^k(\Sym^2 E)=\bigoplus_{\rho\vdash k}\Sch_{2\rho}E,
 \qquad
 \Sym^k(\Lambda^2 E)=\bigoplus_{\rho\vdash k}\Sch_{(2\rho)'}E .
\end{equation}
The first decomposition has even rows and the second has even columns. Each admissible shape occurs once. The second identity also follows from the first by the transposition rule.

\lead{Orthogonal invariants}
The first fundamental theorem for \(\OO(V,g)\) says that the polynomial invariants of a list of covectors are generated by their pairwise scalar products. For \(\SO(V,g)\) one also allows oriented determinants of \(n\) covectors \cite{Weyl}. In terms of types, the orthogonal restriction rule \cite[Corollaries~3.3 and 3.6]{DH} and its twist by the determinant read
\begin{equation}\label{orthrule}
\begin{aligned}
 \dim(\Sch_\lambda V)^{\OO}
    &=1 &&\text{if all rows are even},\\
 \dim(\Sch_\lambda V\otimes\det V)^{\OO}
    &=1 &&\text{if there are exactly \(n\) rows, all odd}.
\end{aligned}
\end{equation}

Each dimension is zero otherwise for diagrams of height at most
\(n\). The second test follows from the first by adding a full column.
The two tests together give the special orthogonal invariants, since a
reflection splits them into its two eigenspaces.
Lemma~\ref{signature} transfers these counts to every real signature.

\section{A linearized Poincaré lemma}\label{app:poincare}

The covariant Poincaré lemma for linearized gravity
\cite[Appendix~A.2, eq.~(A.1)]{CH} describes closed expressions in
linearized curvature jets up to exterior polynomials in the curvature
two-forms. Here a single derivative of curvature occurs, and we need
a primitive involving no derivatives of curvature. We give a direct
proof of this homogeneous case, keeping track of the derivative count.

\begin{lem}\label{koszul}
Write \(\mathcal K(h)\) for the linearization of curvature at a constant metric in the direction of a symmetric field \(h\). Suppose a tensor-valued \(l\)-form, \(1\le l<n\), is a constant-coefficient polynomial of bidegree \((N-1,1)\) in \(\mathcal K(h)\) and its full ordinary derivative. If it is closed for every \(h\), it has a primitive homogeneous of degree \(N\) in \(\mathcal K(h)\). For tensor representations of \(\OO(V,g)\) or \(\SO(V,g)\), equivariant data admit an equivariant primitive.
\end{lem}
\begin{proof}
Polarize in \(N\) independent fields and replace differentiation of field \(i\) by multiplication by a formal covector \(\xi_i\). This records all constant-coefficient expressions faithfully, as one sees by testing on fields \(h_i(x)=H_i\exp(\xi_i(x))\) with \(H_i\) constant. Exterior differentiation becomes multiplication by \(\Xi=\sum_i\xi_i\) in the exterior algebra.

\lead{The symbol module for one field}
Let \(S=\Sym V\) be the polynomial ring in the components of a covector
\(\xi\), with \(S_j=\Sym^j V\). Put \(A=S\otimes\Sym^2 V\),
\(B=S\otimes V\) and
\[
 a\colon A\longrightarrow B,\qquad
          (aL)^i=L^{ij}\xi_j,\qquad
 M=\ker a,\quad I=\im a,\quad\cN=B/I.
\]
We use the ordinary polynomial degree. Thus \(a\) has degree one,
\(M_j=\ker(A_j\to B_{j+1})\), \(I_j=a(A_{j-1})\) and
\(\cN_j=B_j/I_j\), with negative degrees zero. The components of
\(\mathcal K\) and its derivatives belong to \(M\), since their
symbols vanish on \(\xi\odot u\) for all \(u\). This follows either
by the linearized curvature formula or by varying the flat metric
along infinitesimal diffeomorphisms.

In \(\cN\) the relation \(v\,\xi(w)=-w\,\xi(v)\) gives
\(\cN_0=V\) and \(\cN_1=\Lambda^2 V\). A term
\(v\,\xi(w)\xi(z)\) is symmetric in the last two arguments and
alternating in the first and either of the others. Since
\((23)=(12)(13)(12)\), it is zero. Hence \(\cN_j=0\) for \(j\ge2\).
The map \(a\) is injective on constants. In degree one it is
surjective onto \(B_2\), of the same dimension as \(A_1\).
Thus \(M_0=M_1=0\), and
\[
 \dim M_2=\binom{n+1}{2}^{\!2}-n\binom{n+2}{3}
          =\frac{n^2(n^2-1)}{12}=\dim\cR .
\]
The last equality follows by subtracting \(\dim\Lambda^4 V^*\)
from \(\dim\Sym^2(\Lambda^2V^*)\). By \eqref{jet} and
Lemma~\ref{pure}, the components of \(\mathcal K\) span a copy of
\(\cR^*\), hence all of \(M_2\).

\lead{The complex with a free factor}
For a tensor product \(F\) of graded modules in distinct variables,
taken over the ground field, write
\[
 H^l_w(F)=
 \frac{\ker(\Xi\w\cdot:\Lambda^l V^*\otimes F_w
                      \to\Lambda^{l+1}V^*\otimes F_{w+1})}
      {\im(\Xi\w\cdot:\Lambda^{l-1}V^*\otimes F_{w-1}
                      \to\Lambda^l V^*\otimes F_w)} .
\]
Here \(w\) is the total polynomial degree and negative exterior
degrees give zero. We suppress any constant tensor factors.

\smallskip
\noindent\emph{Claim.} If one factor is free over its polynomial ring,
then \(H^l_w(F)=0\) for \(l<n\).
Indeed, replace that factor's variable \(\xi_i\) by
\(\Xi=\xi_i+\sum_{j\ne i}\xi_j\). Translation by the sum of the
remaining variables is invertible on polynomials with coefficients
in the remaining modules. For a term homogeneous of degree \(j\)
in \(\Xi\), the operator \(b=\sum_a\iota_{e_a}\partial/\partial\Xi_a\)
satisfies
\[
          b(\Xi\w\eta)+\Xi\w b\eta=(j+n-l)\eta .
\]
The derivative of the coefficients contributes \(j\), and
\(\sum_a\iota_{e_a}(\theta^a\w\eta)=(n-l)\eta\).
Dividing by \(j+n-l>0\) yields a primitive for each closed term.

\lead{The two connecting maps}
In variable \(i\), tensor the following exact sequences with the
remaining factors \(F\), suppressing superscripts for \(i\).
\[
 0\longrightarrow I\longrightarrow B\longrightarrow\cN\longrightarrow0,
 \qquad
 0\longrightarrow M\longrightarrow A\xrightarrow{\,a\,}I\longrightarrow0.
\]
The differential raises both indices by one. The free-factor claim
applied to \(B,A\) makes the following connecting maps isomorphisms
for \(l<n\).
\[
 H^{l-2}_{w-1}(\cN\otimes F)
   \xrightarrow{\ \sim\ }H^{l-1}_{w}(I\otimes F)
   \xrightarrow{\ \sim\ }H^l_w(M\otimes F).
\]
For the first map lift a cocycle to \(B\) without changing its degree
and apply \(\Xi\w\cdot\). The result lies in \(I\) and has weight \(w\).
For the second lift to \(A\) through \(a\), lowering the degree to
\(w-1\), and apply \(\Xi\w\cdot\) again. The result lies in \(M\) and
has weight \(w\). This also explains the grading shifts without any
regrading of the modules.

The polarized symbol satisfies the kernel condition in each field
separately. Indeed, replacing any one field by an infinitesimal
diffeomorphism kills its linearized curvature and all its derivatives.
The intersection of these \(N\) kernels is
\(\bigotimes_i M^{(i)}\), as is seen by choosing a vector space
complement to \(M^{(i)}\) in each \(A^{(i)}\) and expanding the tensor
product. The closed form has total weight \(2N+1\) in this intersection.
Using the inverse isomorphisms once per field reduces its cohomology
group to
\[
              H^{l-2N}_{N+1}(\cN^{(1)}\otimes\cdots\otimes\cN^{(N)})=0,
\]
because each factor has degree at most one. A primitive exists at
weight \(2N\) in the product of the \(M^{(i)}\). Each factor starts in
degree two, so all of them belong to \(M_2\). This gives a primitive
in undifferentiated linearized curvatures. Symmetrize in the fields.
In these finite-dimensional spaces the map onto exact forms admits
an equivariant splitting by complete reducibility, also in indefinite
signature by complexification and taking real parts.
\end{proof}

\section{Null curvature Lagrangians}\label{app:null}

Global descriptions of metric-independent integrals involve characteristic
numbers and divergence terms \cite[Theorem~4.7.4]{Gilbook}.
For example, Navarro and Navarro \cite[Theorem~2]{NNGB} characterize
the Pfaffian up to scale and a divergence among homogeneous differential
invariants whose integral on some compact oriented manifold is nonzero
and independent of the metric. Here we restrict the order to at most
two and determine the null densities pointwise, including those that
change sign with orientation. The argument is local, works in each
signature and requires neither homogeneity nor a nonzero integral.
We use the leading part of the linearizations of the Euler identity at
an arbitrary metric.

\begin{thm}\label{kernel}
The kernel of the Euler--Lagrange operator on natural metric densities of order at most two is zero in odd dimension. In even dimension its orientation-independent part has basis \(\mathcal L_{n/2}|\mu_g|\). An orientation adds precisely the densities
\[
           J_\alpha|\mu_g|,\qquad J_\alpha\mu_g=p_\alpha,
                           \qquad \alpha\vdash t,\quad n=4t .
\]
\end{thm}

Write the density in an adapted frame as \(F(R)|\mu_g|\), where \(F\) is smooth on the whole space \(\cR\). All derivatives of \(F\) below are taken at fixed metric in this frame. We first use mixed variations at arbitrary background metrics to show that \(F\) is a polynomial, and to obtain a vanishing condition on each of its polarizations.

\begin{lem}\label{null:mixed}
Suppose that \(F(R)|\mu_g|\) is null. For every \(R\in\cR\) and \(k\ge1\),
\[
 D^kF_R[\qel(u_1,p_1),\ldots,\qel(u_k,p_k)]=0
 \quad\text{if the list } I=(p_1,u_1,\ldots,p_k,u_k)
 \text{ is dependent}.
\]
In particular \(F\) is a polynomial of degree at most \(\lfloor n/2\rfloor\).
\end{lem}
\begin{proof}
For \(k=1\) a dependent pair gives \(\qel(u_1,p_1)=0\). For \(k\ge2\)
first assume \(\sum_i p_i=0\). In coordinates centred at the chosen point
let \(L=vF\) be the density coefficient in \eqref{totalEuler}.
Differentiate the identity \(\mathcal E(F)=0\) in the \(k-1\) metric
directions
\[
 h_i(x)=u_i^2\exp(a\,p_i(x)),\qquad 1\le i<k,
\]
where \(p_i(x)\) are linear functions, and pair the result at zero with
\(u_k^2\). The real parameter \(a\) records the total number of derivatives
falling on the variations. The coefficient of \(a^{2k}\) can only come
from the last term of \eqref{totalEuler}. Each variation must differentiate
a second-jet argument of \(\partial L/\partial g_{ab,ij}\), and both total
derivatives must then act on the product of exponentials. Since their
phase covectors sum to \(-p_k\) for \(i<k\), we obtain
\[
 \begin{aligned}
 0&=D_X^k L[u_1^2\otimes p_1^2,\ldots,u_k^2\otimes p_k^2]\\
  &=v(-1/2)^k D^kF_R[\qel(u_1,p_1),\ldots,\qel(u_k,p_k)]
 \end{aligned}
\]
by \eqref{jet}. The frame and volume are fixed in differentiation with
respect to \(X=g_{(2)}\). Every background \(R\) occurs by Lemma~\ref{pure}.

On a generic dependent list there is a relation
\[
       \sum_i(\alpha_i p_i+\beta_i u_i)=0,\qquad \prod_i\alpha_i\ne0 .
\]
Indeed, put \(d=\min(n,2k-1)\). Lists in which every \(d\) columns are independent are dense among the dependent lists, as one sees by factoring a matrix of rank at most \(d\) through \(\R^d\) and perturbing both factors. For such a list the kernel lies in no coordinate hyperplane, hence not in their finite union. Replacing \(p_i\) by \(\alpha_i p_i+\beta_i u_i\) multiplies the test by \(\alpha_i^2\). This proves the result by continuity. The same matrix factorization extends the identity to complex dependent lists, by polynomiality in the covectors.

For \(k=\lfloor n/2\rfloor+1\) dependence is automatic. Since the \(\qel(u,p)\) span \(\cR\) by Lemma~\ref{pure}, \(D^kF_R=0\) everywhere, and Taylor's formula proves the degree bound.
\end{proof}

\begin{proof}[Proof of Theorem~\ref{kernel}]
Fix \(1\le k\le\lfloor n/2\rfloor\) and evaluate the polarization
\(D^kF_0/k!\) on the tests of Lemma~\ref{null:mixed}. Split the resulting
polynomial in the list \(I\) into its even and odd parts under reflection.
Both vanish on dependent lists and are quadratic in each covector.
We work over \(\C\) after polarization.

\lead{Even part}
By orthogonal invariant theory \cite{Weyl} this part is \(H(M)\), where
\(M=I^{\mathsf T}g^{-1}I\) and \(I\) is written in columns. Every complex
symmetric matrix of size \(2k\) and rank \(d\) is congruent to
\(\operatorname{diag}(\Id_d,0)\), and \(2k\le n\). It therefore admits a
Gram realization by a list spanning a nondegenerate space of dimension
\(d\). In particular \(H\) vanishes on all singular symmetric matrices,
even though some of these may also have independent realizations.

The determinant in the independent symmetric entries is irreducible.
Indeed, its zero locus is the closure of the congruence orbit of corank
one, and on \(\operatorname{diag}(1,\ldots,1,z)\) it has a simple zero.
It thus divides \(H\). By surjectivity of the Gram map and homogeneity,
\(H\) has degree \(2k\) in the entries of \(M\), so \(H=c\det M\).
It is important to divide in the Gram variables. For \(2k=n\) this gives
\(\det M=\det(g^{-1})(\det I)^2\), with both factors of \(\det I\).
By \eqref{lovhigh} the even part of \(F\) is a combination of the
\(\mathcal L_k\), including the constant term.

\lead{Odd part}
For \(2k<n\) this part vanishes by Lemma~\ref{reflection}.
For \(2k=n\) write \(\Delta(I)\mu_g=\bigwedge_i(p_i\w u_i)\).
The special orthogonal invariant theorem gives a factor \(\Delta(I)\)
in every odd monomial, since a nonzero determinant must use all \(n\)
labels. Dividing by this factor leaves an orthogonally invariant multilinear
form \(\Phi(I)\), alternating within pairs and symmetric among pairs.

Consequently \(\Phi\) is a symmetric \(k\)-linear invariant of the two-forms \(p_i\w u_i\), identified with skew endomorphisms. Denote its diagonal polynomial by \(P\). On each test the curvature form is \((p_i\w u_i)\otimes(p_i^\sharp\otimes u_i-u_i^\sharp\otimes p_i)\). Hence the odd scalar times \(\mu_g\) equals \(P(\Omega)\) by polarization. This evaluation is injective. Indeed the exterior product is generically nonzero, and after cancellation the multilinear invariant is determined on all arguments, since simple two-forms span.

As in Lemma~\ref{invpoly}, restriction to two-dimensional skew
blocks gives symmetric polynomials in the squared block parameters.
In even dimension we still use the full orthogonal group on the quotient
\(\Phi\), so each sign can be changed independently. The elementary symmetric polynomials are the characteristic coefficients defining the \(p_j\). Hence \(k=2t\) for any nonzero odd term, and the independent products are precisely the \(p_\alpha\), \(\alpha\vdash t\). They are real, so the same basis works over \(\R\).

\lead{Returning to the first variation}
These characteristic forms are null. Identify the moving pseudo-orthonormal frames by fibrewise isometries equal to the identity off the support of the variation. If \(\dot\gamma\) is the connection variation, invariance and the Bianchi identity give
\[
        \delta P(\Omega)=k\,\dd P_{\rm pol}(\dot\gamma,\Omega,\ldots,\Omega)
\]
with compactly supported primitive. For the even terms Lemma~\ref{lem:lovvar} gives zero at \(2k=n\) and nonzero multiples of the independent \(L_k\) at \(2k<n\). The top even term is nonzero by \eqref{lovhigh} on a coframe. Requiring naturality under all local diffeomorphisms removes the odd part, which completes the proof.
\end{proof}

\Needspace{25\baselineskip}
\section*{Index of notation}
\phantomsection\addcontentsline{toc}{section}{Index of notation}
\begingroup\small
\renewcommand{\arraystretch}{1.055}
\begin{tabular*}{\linewidth}{@{}l@{\extracolsep{\fill}}lr@{}}
\toprule
Symbol & Meaning & Page\\
\midrule
\(\cD_3\) & Symmetric divergence-free natural two-tensors & \pageref{EL}\\
\(\mu_g,\ |\mu_g|\) & Volume form and metric density & \pageref{EL}\\
\(\mathcal E\) & Euler--Lagrange tensor, with the sign in \eqref{EL} & \pageref{EL}\\
\(\mathcal L_j,\ L_j\) & Lovelock scalar and tensor & \pageref{evenformulas}\\
\(A,\ D_k\) & Endomorphisms of middle-degree forms & \pageref{starform}\\
\(I_{t,k},\ H_{t,k}\) & Curvature scalar and its variation in dimension \(4t\) & \pageref{starform}\\
\(c_\alpha,\ C_P\) & Characteristic polynomial products and Cotton tensor & \pageref{cottondef}\\
\(p_\alpha,\ J_\alpha\) & Pontryagin form and corresponding top-degree scalar & \pageref{thB}\\
\(\Top,\ \mathcal I_t\) & Top coefficient and generating polynomial & \pageref{eulerpoly}\\
\(K,\ r(R),\ u(S)\) & Unit curvature and forms on three copies & \pageref{shiftcurv}\\
\(X,\ B\) & Arrays \(g_{(2)},g_{(3)}\) of ordinary derivatives & \pageref{jet}\\
\(\qel,\ \cel\) & Elementary curvature and derivative directions & \pageref{jet}\\
\(\varrho_2,\ \varrho_3\) & Linear maps to \(R,\nabla R\) at \(g_{(1)}=0\) & \pageref{jet}\\
\(P^{abcd},\ Q^{ab}\) & Curvature differential and its contraction & \pageref{localvariation}\\
\(M_{t,k}\) & Coefficient in the conformal variation & \pageref{traceH}\\
\(X_\lambda,\ P_i(z)\) & Complex space form and its polynomial & \pageref{block4}\\
\(\cR,\ \cC,\ \cH\) & Algebraic curvature jets and fourth-order directions & \pageref{pure}\\
\(F_{d,m},\ \Test\) & Polarized coefficient and its polynomial test & \pageref{evaluation}\\
\(\Sch_\lambda,\ \lambda'\) & Schur functor and transposed partition & \pageref{cauchy}\\
\(M_\beta\) & Label space for the quadratic multiplicity bound & \pageref{quad}\\
\(\tau,\ U,\ \sfB\) & Tensor-valued forms in the linear case & \pageref{pot}\\
\(Q_0,\ \Omega\) & Polynomial on skew endomorphisms and curvature form & \pageref{Qform}\\
\(\gamma,\ \operatorname{CS}_P\) & Connection matrix and transgression form & \pageref{cottonframe}\\
\bottomrule
\end{tabular*}
\endgroup

\clearpage
\begingroup
\linespread{.985}
\endgroup
\end{document}